\documentclass[11pt]{article}
\usepackage{lmodern}
\usepackage[a4paper,hmargin=29mm,vmargin=27.5mm]{geometry}
\usepackage{amsmath,amssymb,amsthm,mathtools}
\usepackage{tikz}
\usepackage{caption}
\usetikzlibrary{arrows.meta,decorations.markings}
\tikzset{point/.style={circle,fill=black,inner sep=1.65pt},
         path arrow/.style={-{Stealth[length=2mm]},semithick,shorten >=2.3pt,shorten <=2.3pt},
         ordinary edge/.style={path arrow,draw=black!58,line width=.45pt},
         flipped edge/.style={path arrow,draw=blue!55!black,line width=1.8pt,
           -{Stealth[length=2.65mm,width=2.05mm]}}}
\usepackage[hidelinks]{hyperref}
\hypersetup{pdftitle={A Sharp Threshold for Reconfiguring k-Edge-Connected Orientations by Single-Edge Flips},pdfauthor={Yusuke Kobayashi},pdfsubject={Graph orientations and combinatorial reconfiguration},pdfkeywords={edge-connectivity, graph orientation, edge flip, reconfiguration}}
\newtheorem{theorem}{Theorem}[section]
\newtheorem{lemma}[theorem]{Lemma}
\newtheorem{proposition}[theorem]{Proposition}

\newtheorem{claim}{Claim}[theorem]
\theoremstyle{definition}
\newtheorem{example}[theorem]{Example}
\newtheorem{remark}[theorem]{Remark}
\newcommand{\out}{d^+}
\newcommand{\inn}{d^-}
\newcommand{\Fk}{\mathcal G_k}
\newcommand{\ind}{\mathbf 1}
\title{A Sharp Threshold for Reconfiguring\\ $k$-Edge-Connected Orientations by Single-Edge Flips}
\author{Yusuke Kobayashi\thanks{Research Institute for Mathematical Sciences, Kyoto University, Kyoto 606-8502, Japan.\newline \href{mailto:yusuke@kurims.kyoto-u.ac.jp}{\texttt{yusuke@kurims.kyoto-u.ac.jp}}.}}
\date{}
\begin{document}
\lefthyphenmin=2 \righthyphenmin=3
\maketitle
\begin{abstract}
An orientation of an undirected graph $G$ is $k$-edge-connected if every nonempty proper vertex set has at least $k$ outgoing edges. In the \emph{edge-flip graph}, two $k$-edge-connected orientations of $G$ are adjacent if one is obtained from the other by reversing a single edge. We prove that this graph is nonempty and connected if and only if $G$ is $(2k+1)$-edge-connected. This answers a question of Ito et al., who proved sufficiency for $(2k+2)$-edge-connected graphs. To prove the new bound, we introduce a rooted version of the problem and apply a sequence of contractions. For the graphs that remain, we prove an analogue of Nash-Williams' orientation theorem. It gives an orientation with at least $k+1$ edges in each direction across every cut with at least two vertices on each side. We use its outdegrees as a common target when transforming one orientation into another.
\end{abstract}

\section{Introduction}
Let $G=(V,E)$ be an undirected graph and let $k$ be a positive integer. An orientation $D$ of $G$ is \emph{$k$-edge-connected} if, for every nonempty proper subset $X$ of $V$, at least $k$ edges are directed from $X$ to $V\setminus X$. Robbins~\cite{robbins} characterized graphs admitting a strongly connected orientation as the $2$-edge-connected graphs. Nash-Williams~\cite{nw} proved that $G$ admits a $k$-edge-connected orientation if and only if $G$ is $2k$-edge-connected. We study how to transform one such orientation into another while preserving $k$-edge-connectivity throughout.

Frank~\cite{frank} considered moves that reverse all the edges of a directed path or cycle at once. He proved that such moves connect all $k$-edge-connected orientations of a given graph. Donald and Elwin~\cite{de} studied which path and cycle reversals suffice for strong orientations. Blind, Knauer, and Valicov~\cite{bkv} used path reversals to move between outdegree vectors and cycle reversals to enumerate $k$-edge-connected orientations with a fixed outdegree vector. Even with prescribed outdegrees, finding a shortest sequence can be difficult. Aichholzer et al.~\cite{aich} showed that deciding whether two directed cycle reversals suffice is NP-complete for planar graphs.

In this paper each move reverses a single edge. Following Ito et al.~\cite{ito}, let $\Fk(G)$ denote the \emph{edge-flip graph}. Its vertices are the $k$-edge-connected orientations of $G$, and two are adjacent if they differ on exactly one edge. For general background on reconfiguration, see~\cite{nishimura,heuvel}. For $k=1$, Greene and Zaslavsky~\cite{gz} proved by means of hyperplane arrangements that $\Fk(G)$ is nonempty and connected precisely when $G$ is $3$-edge-connected. Fukuda, Prodon, and Sakuma~\cite{fps} gave a graph-theoretic proof. In a $3$-edge-connected graph the flip distance between two strongly connected orientations equals the number of edges on which they differ. In other words, one can pass from either orientation to the other by flipping only the edges on which they differ, each exactly once.

For general $k$, Ito et al.~\cite{ito} proved that $\Fk(G)$ is connected if $G$ is $(2k+2)$-edge-connected. Their proof has two steps. First, their augmentation theorem transforms each of two given $k$-edge-connected orientations into a $(k+1)$-edge-connected orientation by single-edge flips without decreasing edge-connectivity.\footnote{For $k\in\{2,3\}$, Hoppenot and Szigeti~\cite{hs} showed that at most $k(|V|-1)$ flips suffice to reach $k$-edge-connectivity in a $2k$-edge-connected graph.} Second, Frank's theorem joins the two resulting orientations by reversals of directed paths and cycles, with $(k+1)$-edge-connectivity after each complete reversal. To carry out one reversal, flip its edges in their order along the path or cycle. After any proper initial segment has been reversed, only its two endpoints have changed outdegree, one by $+1$ and the other by $-1$. For every vertex set, the number of edges leaving it therefore decreases by at most one. The extra unit on every cut ensures $k$-edge-connectivity after each individual flip. Retracing the augmentation sequence from the second orientation completes the transformation. M\"uhlenthaler, Peyrille, and Szigeti~\cite{mps} extended this reconfiguration theorem to hypergraphs under the assumption of $(k+1,k+1)$-partition-connectivity, which for graphs is equivalent to $(2k+2)$-edge-connectivity.

When the minimum cut has size exactly $2k+1$, no orientation can direct $k+1$ edges each way across that cut. Thus the intermediate orientations used by Ito et al.\ do not exist. For $k\ge2$, they asked whether the edge-flip graph is nevertheless connected in this remaining case. Write $\lambda(G)$ for the minimum size of an edge cut of $G$. The following characterization is the main theorem of this paper.
\begin{theorem}\label{th:main}
Let $k\ge1$ be an integer and let $G$ be a finite loopless undirected multigraph with at least two vertices, where parallel edges are distinguished. Then $\Fk(G)$ is nonempty and connected if and only if $\lambda(G)\ge 2k+1$.
\end{theorem}
Theorem~\ref{th:main} answers the question of Ito et al.\ Among graphs that admit a $k$-edge-connected orientation, the only obstruction to connectivity of the edge-flip graph is a cut of size $2k$. Such a cut has exactly $k$ edges in each direction in every feasible orientation, so none of its edges can be flipped. In fact, all $\binom{2k}{k}$ choices of the $k$ edges entering one side occur, and different choices belong to different components (Proposition~\ref{pr:sharp}). At a cut of size $2k+1$, only an edge in the majority direction can be flipped. An edge may belong to several such cuts, and a flip must meet all their requirements simultaneously.

\subsection*{Proof overview}
Call a cut \emph{nontrivial} if each side contains at least two vertices. When the minimum cut has size $2k+1$, even one such cut prevents a $(k+1)$-edge-connected orientation. Our proof for $k\ge2$ first removes the nontrivial cuts of size $2k+1$ by contraction. We can then seek the extra unit of connectivity needed for single-edge flips on the nontrivial cuts, and deal separately with vertices at which the indegree or outdegree equals $k$.

The reduction requires a stronger induction statement. If a nontrivial cut has size $2k+1$, contracting either side gives a smaller graph. A cut edge occurs in both contractions, however, and flip sequences supplied by connectivity alone need not reverse it at the same time. We therefore distinguish a vertex $r$ of degree $2k+1$ and prove two properties about the edges at $r$ (Proposition~\ref{pr:rooted}). First, any prescribed edge in the majority direction at $r$ can be made flippable using only preliminary flips away from $r$. Second, two orientations agreeing at $r$ can be joined so that the subsequence of flips at $r$ reduces to the empty sequence by deleting consecutive pairs of identical edges. Applied at the contracted vertices, the first property lets one side prepare a flip prescribed on the other. The second lets us match the remaining internal edges while canceling the temporary flips on the common cut.

The second reduction deals with two-element sets. It allows us to assume that every pair joined to the rest of the graph by exactly $2k+2$ edges contains $r$, provided that there are at least four vertices. In the graphs left by the reductions, Proposition~\ref{pr:round} gives a $k$-edge-connected orientation $D^\ast$ in which the indegree and outdegree of each vertex differ by at most one and each nontrivial cut has at least $k+1$ edges in each direction. This is the analogue of Nash-Williams' theorem that we need. To construct $D^\ast$, we start with half the degree at each vertex as a fractional outdegree. Two fractional entries can be rounded in opposite directions whenever no cut attaining the required lower bound separates their vertices. The condition on two-element sets lets us continue in this way until at most six entries remain, and then round the remaining entries simultaneously.

To see how $D^\ast$ is used, consider two orientations that agree at $r$. By reversing $D^\ast$ if necessary, we may match their outdegree at $r$. From each orientation we can then reach the outdegrees of $D^\ast$ by flips away from $r$. The edges on which the resulting orientations differ form a union of edge-disjoint directed cycles. To reverse one cycle, the extra unit on nontrivial cuts permits a transfer of one unit of outdegree between two vertices. At a vertex of indegree or outdegree $k$, even one loss can violate the singleton bound. We use auxiliary flips to prepare these vertices and undo them after the reversal, so that only the cycle edges have changed when the sequence ends. Concatenating the cycle reversals and retracing the second sequence of outdegree adjustments joins the two given orientations.

\subsection*{Organization}
Section~\ref{sec:pre} introduces the notation and two basic lemmas on tight cuts. Section~\ref{sec:rooted} states the rooted form of the theorem. Section~\ref{sec:red} reduces the proof to graphs with no nontrivial cut of size $2k+1$. For the graphs left by the reductions, Section~\ref{sec:round} constructs a target orientation and Section~\ref{sec:move} shows how to match its outdegrees. Section~\ref{sec:cycle} uses path and cycle reversals to prove the rooted proposition. Section~\ref{sec:finish} completes the proof of Theorem~\ref{th:main}.

\section{Preliminaries}\label{sec:pre}
\subsection{Orientations and cuts}\label{sec:cuts}
Throughout the paper, $k$ is a fixed positive integer. We write $G=(V,E)$ for an undirected graph with vertex set $V$ and edge set $E$. All graphs are finite and loopless, have at least two vertices, and may have parallel edges. Each edge has its own label, which is retained under contraction unless the edge becomes a loop and is deleted. An \emph{orientation} $D$ of $G$ is obtained by assigning to each edge $uv\in E$ one of the two directions $u\to v$ and $v\to u$. A \emph{flip} reverses the direction of one edge.

For $X\subseteq V$, put $\bar X=V\setminus X$ and let $\delta_G(X)$ be the set of edges with one endpoint in $X$ and the other in $\bar X$. We call $\delta_G(X)$ a \emph{nontrivial cut} if both $X$ and $\bar X$ contain at least two vertices. Write $d_G(X)=|\delta_G(X)|$ for the size of the cut, abbreviating $d_G(X)$ to $d(X)$ when the graph is clear. Let $i(X)$ be the number of edges of $G$ with both endpoints in $X$. For each $v\in V$, let $d_v=d(\{v\})$ be the degree of $v$.

For an orientation $D$ of $G$ and $X\subseteq V$, let $\out_D(X)$ count the edges directed from $X$ to $\bar X$ and let $\inn_D(X)$ count those directed from $\bar X$ to $X$. In particular, $\out_D(X)+\inn_D(X)=d(X)$. For $X=\{v\}$ we write $\out_D(v)$ and $\inn_D(v)$ for the \emph{outdegree} and \emph{indegree} of $v$, respectively. Thus $D$ is $k$-edge-connected if and only if $\out_D(X)\ge k$ for every $\emptyset\ne X\subsetneq V$. Since $\inn_D(X)=\out_D(\bar X)$, the same condition can be stated using incoming edges.

For distinct vertices $u,v\in V$, let
\[
 \lambda_D(u,v)=\min\{\out_D(X):X\subseteq V,\ u\in X,\ v\notin X\}.
\]
By the edge version of Menger's theorem, $\lambda_D(u,v)$ is the maximum number of edge-disjoint directed paths from $u$ to $v$. Thus $D$ is $k$-edge-connected if and only if $\lambda_D(u,v)\ge k$ for every ordered pair $(u,v)$ of distinct vertices.

We call a $k$-edge-connected orientation \emph{feasible}. For a sequence $\alpha=(e_1,\ldots,e_m)$ of edge labels, write $D^\alpha$ for the orientation obtained from $D$ by flipping $e_1,\ldots,e_m$ in that order. The empty sequence leaves $D$ unchanged. We say that $\alpha$ is \emph{feasible from $D$} if $D$ and the orientation reached after each of its flips are feasible.

For two flip sequences $\alpha$ and $\beta$, their concatenation $\alpha\beta$ means that we perform $\alpha$ first and $\beta$ second. We identify a single edge label $e$ with the one-term sequence $(e)$, so $\sigma e$ appends the flip of $e$ to $\sigma$. Write $\alpha^{\rm rev}$ for $\alpha$ in reverse order. For $B\subseteq E$, the \emph{restriction of $\alpha$ to $B$}, denoted by $\alpha|_B$, is the sequence obtained by deleting from $\alpha$ every occurrence of an edge outside $B$.

Write $D[X]$ for the subgraph induced by $X$. A \emph{directed path} $P$ is a sequence of distinct vertices with a specified edge directed from each vertex to the next. For vertices $u$ and $v$ appearing in this order, $P[u,v]$ denotes the subpath from $u$ to $v$, of length zero if $u=v$. A \emph{directed cycle} is a closed directed walk of positive length with distinct vertices except for its first and last vertex. Two oppositely directed parallel edges may form a cycle. We write $D^P$ and $D^C$ for the orientations obtained by reversing all edges of a directed path $P$ or cycle $C$, respectively.

The sum of the outdegrees at the vertices of $X$ counts every edge with its tail in $X$. Each edge internal to $X$ contributes exactly once. Hence
\begin{equation}\label{eq:degree}
 \out_D(X)=\sum_{v\in X}\out_D(v)-i(X),\qquad
 \inn_D(X)=d(X)-\out_D(X)=\out_D(\bar X).
\end{equation}
The directed cut functions $\out_D$ and $\inn_D$ are submodular, and $i$ is supermodular.

For a vector $q\in\mathbb R^V$ and $X\subseteq V$, write $q(X)=\sum_{v\in X}q(v)$.

For a feasible orientation $D$, a nonempty proper set $X\subsetneq V$ is \emph{tight} in $D$ if $\out_D(X)=k$. Thus $\inn_D(X)=k$ precisely when $\bar X$ is tight. We call the cut $\delta_G(X)$ \emph{tight} if $X$ or $\bar X$ is tight.

\subsection{Basic lemmas on tight cuts}\label{sec:basic}
Two sets $Y,W\subseteq V$ \emph{cross} if all four sets $Y\cap W$, $Y\cap\bar W$, $\bar Y\cap W$, and $\bar Y\cap\bar W$ are nonempty. When the cut of $W$ is tight, submodularity determines the lower bound on cuts crossing $W$ from the bounds on cuts that do not cross it. The following lemma also specifies which inequalities to check after reorienting edges inside $W$.
\begin{lemma}\label{le:local}
Let $D$ be an orientation of $G$, and let $\emptyset\ne W\subsetneq V$ satisfy $\out_D(W)=k$ or $\out_D(\bar W)=k$. Then $D$ is feasible if and only if
\[
 \out_D(Y)\ge k
 \qquad\text{for every $\emptyset\ne Y\subsetneq V$ that does not cross $W$.}
\]
In particular, if $D$ is feasible and $D'$ is obtained from $D$ by reorienting edges internal to $W$, then $D'$ is feasible if and only if $\out_{D'}(Y)\ge k$ whenever $Y$ or $\bar Y$ is a nonempty proper subset of $W$.
\end{lemma}
\begin{proof}
Necessity follows from the definition of feasibility. For sufficiency, interchange $W$ and $\bar W$ if necessary so that $\out_D(W)=k$. Let $Y$ cross $W$. Both $Y\cap W$ and $Y\cup W$ are nonempty proper subsets of $V$. Neither crosses $W$, since the first is contained in $W$ and the second contains $W$. Hence submodularity and the hypothesis give
\[
 \out_D(Y)+k
 \ \ge\ \out_D(Y\cap W)+\out_D(Y\cup W)
 \ \ge\ 2k .
\]
Thus $\out_D(Y)\ge k$ for every $Y$ that crosses $W$.

For the last assertion, we have $\out_{D'}(W)=\out_D(W)$ and $\out_{D'}(\bar W)=\out_D(\bar W)$ because only edges internal to $W$ change direction. By the first assertion it suffices to check sets $Y$ that do not cross $W$. For such a $Y$, an internal edge of $W$ can belong to $\delta_G(Y)$ only if $Y$ or $\bar Y$ is a nonempty proper subset of $W$. For every other such $Y$, we have $\out_{D'}(Y)=\out_D(Y)\ge k$.
\end{proof}

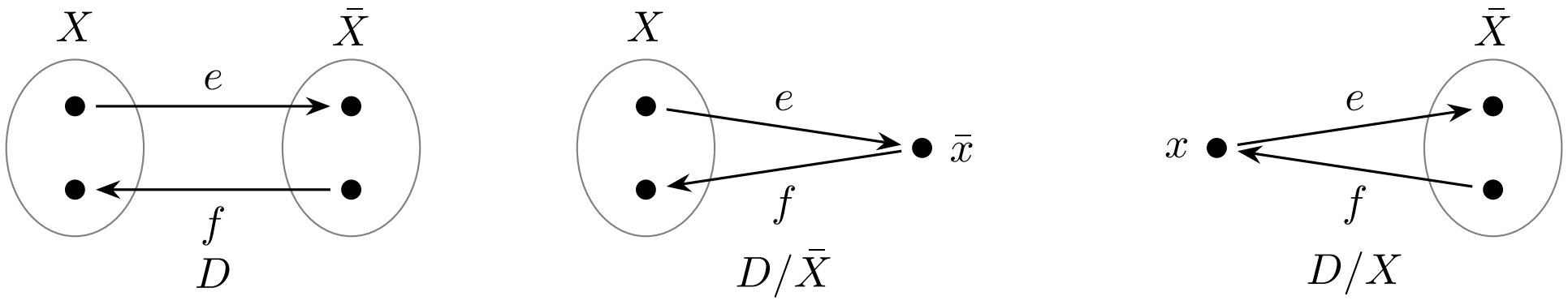
\begin{figure}[tbp]
\centering
\begin{tikzpicture}[x=1cm,y=1cm,font=\small]
  \newcommand{\intactside}[3]{%
    \draw[black!50] (#2,0) ellipse (.56cm and .72cm);
    \node at (#2,.99) {#3};
    \node[point] (#1u) at (#2,.34) {};
    \node[point] (#1d) at (#2,-.34) {};}
  \begin{scope}
    \intactside{L}{0}{$X$}
    \intactside{R}{2.25}{$\bar X$}
    \draw[path arrow] (Lu)--node[above] {$e$} (Ru);
    \draw[path arrow] (Rd)--node[below] {$f$} (Ld);
    \node at (1.125,-1.02) {$D$};
  \end{scope}
  \begin{scope}[xshift=4.65cm]
    \intactside{L}{0}{$X$}
    \node[point,label=right:{$\bar x$}] (bc) at (2.25,0) {};
    \draw[path arrow] (Lu)--node[above] {$e$} (bc);
    \draw[path arrow] (bc)--node[below] {$f$} (Ld);
    \node at (1.125,-1.02) {$D/\bar X$};
  \end{scope}
  \begin{scope}[xshift=9.3cm]
    \node[point,label=left:{$x$}] (xc) at (0,0) {};
    \intactside{R}{2.25}{$\bar X$}
    \draw[path arrow] (xc)--node[above] {$e$} (Ru);
    \draw[path arrow] (Rd)--node[below] {$f$} (xc);
    \node at (1.125,-1.02) {$D/X$};
  \end{scope}
\end{tikzpicture}
\captionsetup{font=footnotesize}
\caption{Two cut edges in $D$ and its contractions. The edge $e$ enters $\bar x$ and leaves $x$, and $f$ has the opposite direction.}
\label{fig:contractions}
\end{figure}

For $\emptyset\ne X\subsetneq V$, write $G/X$ for the graph obtained by contracting $X$ to a single vertex $x$. Similarly, $\bar x$ denotes the vertex obtained by contracting $\bar X$ in $G/\bar X$. For an orientation $D$, write $D/X$ and $D/\bar X$ for the induced orientations of these graphs. Each edge of $\delta_G(X)$ occurs with its original label in both contractions. Figure~\ref{fig:contractions} illustrates the directions of the cut edges before and after contraction.

When a cut has size $2k+1$, feasibility on the two contractions forces the cut to have exactly $k$ edges in one direction. We can then apply Lemma~\ref{le:local} to test feasibility separately on the two sides. In Section~\ref{sec:red} we use this criterion after each flip, so we also specify which orientations of the two contractions fit together.
\begin{lemma}\label{le:gluefeas}
Let $X$ be a nonempty proper subset of $V$ with $d(X)=2k+1$. An orientation $D$ of $G$ is feasible if and only if $D/\bar X$ and $D/X$ are both feasible. Moreover, the map
\[
 D\longmapsto(D/\bar X,D/X)
\]
is a bijection from the feasible orientations of $G$ to the pairs of feasible orientations of $G/\bar X$ and $G/X$ that \textit{agree on $\delta_G(X)$}. Here agreement means that each cut edge enters $\bar x$ in the orientation of $G/\bar X$ if and only if it leaves $x$ in the orientation of $G/X$.
\end{lemma}
\begin{proof}
For each cut in either contraction, the outgoing edges are exactly those leaving its preimage in $G$. This proves the forward implication. Conversely, suppose $D/\bar X$ and $D/X$ are feasible. Let $Y$ be a nonempty proper subset of $V$ that does not cross $X$. Then at least one of $X,\bar X$ lies wholly on one side of $\delta_G(Y)$. Contracting that set preserves the edges leaving $Y$. Hence $\out_D(Y)\ge k$ for every nonempty proper $Y$ that does not cross $X$. In particular, $\out_D(X),\out_D(\bar X)\ge k$. Since $\out_D(X)+\out_D(\bar X)=2k+1$, one of the two equals $k$. Lemma~\ref{le:local} with $W=X$ now gives feasibility of $D$.

The bijection follows because two orientations of the contractions that agree on $\delta_G(X)$ determine a unique orientation of each edge of $G$.
\end{proof}

\section{A rooted form of the main theorem}\label{sec:rooted}
To prove sufficiency in Theorem~\ref{th:main} for $k\ge2$, we strengthen the statement by distinguishing a vertex $r$ and argue by induction on the number of vertices. When there is a nontrivial cut of size $2k+1$, we contract each side in turn and apply the induction hypothesis to the two smaller graphs thus obtained. Each cut edge occurs in both smaller graphs and is incident with the contracted vertex in each. To combine the two flip sequences, we must therefore control the flips at the contracted vertices. This is the role of the root in the following proposition.

Let $B_r=\delta_G(\{r\})$ be the set of edges incident with $r$. A sequence \emph{reduces to the empty sequence} if we can delete it by successively removing two consecutive occurrences of the same edge. For example, if $e\ne f$, the sequence $(e,f,f,e)$ reduces to the empty sequence, whereas $(e,f,e,f)$ admits no such deletion. We apply this condition to a subsequence, typically $\alpha|_{B_r}$, so the two occurrences need only be consecutive in that subsequence. Two facts will be used below. A sequence reducing to the empty sequence restores the direction of every edge. Its restriction to any set of edges also reduces to the empty sequence, because each deletion either removes both occurrences from the restriction or has no effect on it.

The first property below lets us prepare a specified flip at $r$. The second joins orientations that already agree at $r$ and controls all temporary flips there.

\begin{proposition}\label{pr:rooted}
Let $k\ge2$, let $G$ be a $(2k+1)$-edge-connected graph, and let $r$ be a vertex of degree $2k+1$. Then the following two properties hold.
\begin{enumerate}
\renewcommand{\theenumi}{\roman{enumi}}
\renewcommand{\labelenumi}{\textup{(\theenumi)}}
\item\label{prop:prepare} Let $D$ be a feasible orientation of $G$, and let $e$ be an edge in $B_r$. Suppose $e$ leaves $r$ and $\out_D(r)=k+1$, or $e$ enters $r$ and $\inn_D(r)=k+1$. There is a sequence $\alpha$ of edges outside $B_r$ such that $\alpha$ followed by $e$ is feasible from $D$.
\item\label{prop:connect} Let $D$ and $D'$ be feasible orientations of $G$ that agree on $B_r$. There is a feasible flip sequence $\alpha$ from $D$ to $D'$ such that $\alpha|_{B_r}$ reduces to the empty sequence.
\end{enumerate}
\end{proposition}

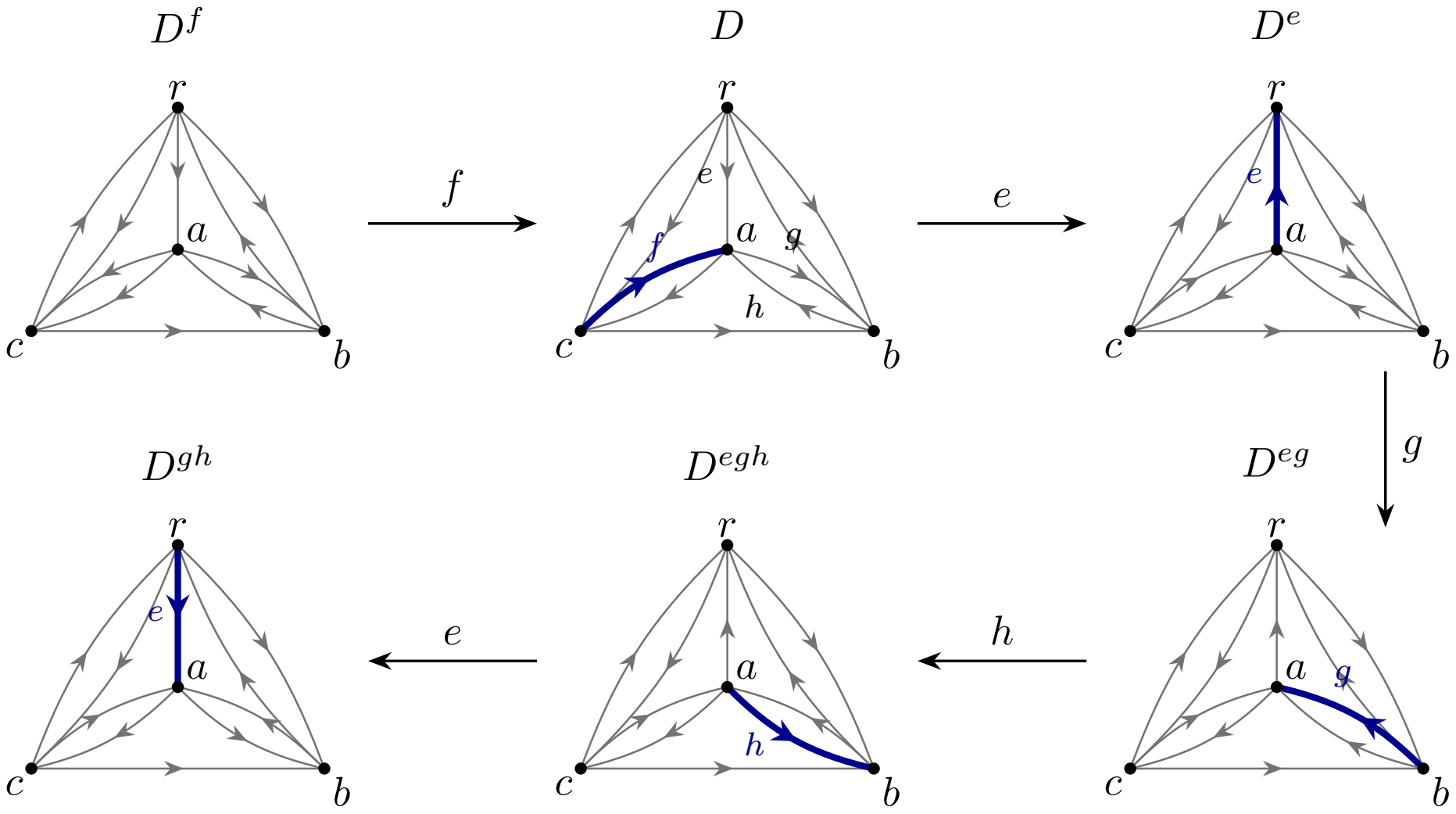
\begin{figure}[tbp]
\centering
\begin{tikzpicture}[x=1cm,y=1cm,font=\small,
  ordinary/.style={draw=black!55,line width=.48pt},
  selected/.style={draw=blue!55!black,line width=1.55pt},
  forward/.style={postaction={decorate},decoration={markings,
    mark=at position .52 with {\arrow{Stealth[length=1.5mm 1.0,width=1mm 1.8]}}}},
  backward/.style={postaction={decorate},decoration={markings,
    mark=at position .52 with {\arrowreversed{Stealth[length=1.5mm 1.0,width=1mm 1.8]}}}},
  panel transition/.style={-{Stealth[length=2mm]},line width=.65pt}]
  \newcommand{\rootpanel}[8]{%
    \begin{scope}[shift={(#1,#2)}]
      \tikzset{track e/.style={ordinary},track f/.style={ordinary},
               track g/.style={ordinary},track h/.style={ordinary}}
      \def\lastflip{#8}
      \ifx\lastflip\empty\else
        \tikzset{track #8/.style={selected}}
      \fi
      \coordinate (r) at (0,1.03);
      \coordinate (c) at (-1.24,-.86);
      \coordinate (b) at (1.24,-.86);
      \coordinate (a) at (0,-.17);
      \foreach \endpt in {b,c}{
        \draw[ordinary,forward] (r) to[bend left=13] (\endpt);
        \draw[ordinary,backward] (r) to[bend right=13] (\endpt);
      }
      \draw[ordinary,forward] (c)--(b);
      \draw[ordinary,backward] (c) to[bend right=16] (a);
      \draw[track e,#4] (r)--(a);
      \draw[track f,#5] (c) to[bend left=16] (a);
      \draw[track g,#6] (a) to[bend left=16] (b);
      \draw[track h,#7] (a) to[bend right=16] (b);
      \foreach \v/\where in {r/above,a/above right,b/below right,c/below left}{
        \fill (\v) circle (1.45pt);
        \node[\where,inner sep=1.8pt] at (\v) {$\v$};
      }
      \coordinate (label e) at (-.19,.45);
      \coordinate (label f) at (-.61,-.15);
      \coordinate (label g) at (.56,-.08);
      \coordinate (label h) at (.23,-.65);
      \ifx\lastflip\empty\else
        \node[font=\scriptsize,text=blue!55!black] at (label #8) {$#8$};
      \fi
      \node at (0,1.73) {#3};
    \end{scope}}
  \rootpanel{0}{0}{$D^f$}{forward}{backward}{forward}{backward}{}
  \rootpanel{4.65}{0}{$D$}{forward}{forward}{forward}{backward}{f}
  \foreach \edge in {e,g,h}
    \node[font=\scriptsize] at (label \edge) {$\edge$};
  \rootpanel{9.30}{0}{$D^e$}{backward}{forward}{forward}{backward}{e}
  \rootpanel{9.30}{-3.70}{$D^{eg}$}{backward}{forward}{backward}{backward}{g}
  \rootpanel{4.65}{-3.70}{$D^{egh}$}{backward}{forward}{backward}{forward}{h}
  \rootpanel{0}{-3.70}{$D^{gh}$}{forward}{forward}{backward}{forward}{e}
  \draw[panel transition] (1.61,.05)--node[above] {$f$} (3.04,.05);
  \draw[panel transition] (6.26,.05)--node[above] {$e$} (7.69,.05);
  \draw[panel transition] (10.22,-1.20)--node[right] {$g$} (10.22,-2.52);
  \draw[panel transition] (7.69,-3.65)--node[above] {$h$} (6.26,-3.65);
  \draw[panel transition] (3.04,-3.65)--node[above] {$e$} (1.61,-3.65);
\end{tikzpicture}
\captionsetup{font=footnotesize}
\caption{The flips in Example~\ref{ex:rooted}, from $D^f$ to $D^{gh}$. Each highlighted edge has just been flipped.}
\label{fig:rooted-example}
\end{figure}

\begin{example}\label{ex:rooted}
Take $k=2$. To form the graph $G$ in Figure~\ref{fig:rooted-example}, double each edge of the cycle $r,b,a,c,r$ and add the edges $ra$ and $cb$. It is easy to check that $\lambda(G)=5$ and that an orientation of $G$ is feasible if and only if the indegree and outdegree at each vertex are two and three in some order.

In the orientation $D$, direct the two copies of each cycle edge oppositely and direct the two remaining edges from $r$ to $a$ and from $c$ to $b$. Thus $r$ and $c$ have outdegree three, and $a$ and $b$ have outdegree two. Let $e$ be the edge $r\to a$, let $f$ be the edge $c\to a$, and let $g$ and $h$ be the edges $a\to b$ and $b\to a$, respectively.

For property~\textup{(\ref{prop:prepare})}, start at $D^f$. The prescribed edge $e$ leaves $r$ in the majority direction, but flipping it immediately would give $a$ outdegree four. Flipping $f$ returns us to $D$ and lowers the outdegree of $a$ from three to two. We can now flip $e$.

For property~\textup{(\ref{prop:connect})}, consider $D$ and $D^{gh}$. Both orientations are feasible and agree on every edge incident with $r$. Reversing the two oppositely directed edges $g$ and $h$ exchanges their directions and preserves all outdegrees. Neither $g$ nor $h$ can be flipped first in $D$, since each has a tail of outdegree two. The flip sequence $(e,g,h,e)$ joins $D$ to $D^{gh}$. Flipping $e$ gives $a$ a third outgoing edge, flipping $g$ transfers this extra unit to $b$, and flipping $h$ transfers it back to $a$. The last flip restores $e$. Every orientation in the sequence satisfies the degree criterion, and the subsequence at $r$ is $(e,e)$.
\end{example}

Here is how the rooted statement gives sufficiency in Theorem~\ref{th:main} for $k\ge2$. Attach a new vertex $r$ to one vertex of $G$ by $2k+1$ parallel edges. Two feasible orientations of $G$ can be extended to feasible orientations of the enlarged graph that agree on all the new edges. Property~\textup{(\ref{prop:connect})} joins the extensions, and restricting that sequence to $E(G)$ joins the original orientations. We give the details in Section~\ref{sec:finish}.

In the second reduction of Section~\ref{sec:red}, we will use the following consequence of the two properties at a fixed root.
\begin{lemma}\label{le:specified-root}
Let $G$ admit a feasible orientation and let $r$ be a vertex of degree $2k+1$. If properties~\textup{(\ref{prop:prepare})} and~\textup{(\ref{prop:connect})} of Proposition~\ref{pr:rooted} hold for $G$ at $r$, then $\Fk(G)$ is connected.
\end{lemma}
\begin{proof}
Fix two feasible orientations of $G$. We first match the directions at $r$ in the current orientation to those in the target orientation. The current and target sets of edges leaving $r$ each have size $k$ or $k+1$. As long as the sets differ, choose an edge as follows.
\begin{itemize}
\item If the current set has size $k$, choose an edge in the target set but outside the current set. It enters $r$ in the current orientation, among $k+1$ entering edges.
\item If the current set has size $k+1$, choose an edge in the current set but outside the target set. It leaves $r$ in the current orientation, among $k+1$ leaving edges.
\end{itemize}
Property~\textup{(\ref{prop:prepare})} lets us flip the chosen edge after flips away from $r$. This corrects exactly one disagreement at $r$. Once the two orientations agree at $r$, property~\textup{(\ref{prop:connect})} joins the current orientation to the target.
\end{proof}

Sections~\ref{sec:red}--\ref{sec:cycle} prove Proposition~\ref{pr:rooted} by induction on the number of vertices. Section~\ref{sec:red} handles the induction step whenever one of two contractions is available. In the remaining graphs, Section~\ref{sec:round} constructs the target orientation, Section~\ref{sec:move} shows how to reach its outdegrees, and Section~\ref{sec:cycle} uses path and cycle reversals to establish both rooted properties.

\section{Reducing the rooted problem by contraction}\label{sec:red}
Throughout this section $G,r,k$ satisfy the hypotheses of Proposition~\ref{pr:rooted}. The vertex $r$ has degree $2k+1$, so the minimum cut size is $2k+1$. Our first goal is to reduce the proof to graphs whose nontrivial cuts have size at least $2k+2$. We do so by contracting each side of a nontrivial minimum cut in turn and combining the two resulting flip sequences. A second reduction identifies two vertices distinct from $r$ that are joined by at least $k$ parallel edges. In Section~\ref{sec:reduced-graphs} we show what this implies for two-element sets in the remaining graphs.

\subsection{Contracting the sides of a minimum cut}
For the first reduction, a nontrivial cut of size $2k+1$ gives two smaller graphs by contracting its two sides in turn. Lemma~\ref{le:gluefeas} tells us when a pair of orientations of these graphs gives a feasible orientation of $G$. To combine \emph{sequences} of orientations, we must also arrange for the two contractions to reverse the same cut edge at the same step. The following lemma shows how properties~(\ref{prop:prepare}) and~(\ref{prop:connect}) at the contracted vertices suffice to do this.
\begin{lemma}\label{le:glue}
Let $\delta_G(X)$ be a nontrivial cut of size $2k+1$, with $r\in X$. Suppose properties~(\ref{prop:prepare}) and~(\ref{prop:connect}) hold for $G/\bar X$ at $r$ and at $\bar x$, and for $G/X$ at $x$. Then both properties hold for $G$ at $r$.
\end{lemma}
\begin{proof}
Put $B=\delta_G(X)$. We record an orientation of $G$ as an ordered pair. Its first entry, on $G/\bar X$, records the edges internal to $X$ and the edges of $B$. Its second entry, on $G/X$, records the edges internal to $\bar X$ and the same edges of $B$. By Lemma~\ref{le:gluefeas}, the two entries determine a feasible orientation of $G$ precisely when they are feasible and agree on $B$. An internal flip changes just one entry, whereas a flip on $B$ must be feasible in both. We first realize an arbitrary sequence prescribed in the first entry. This will give property~(\ref{prop:prepare}) and the first stage of property~(\ref{prop:connect}).

\begin{claim}\label{cl:lift-first}
Let $D$ be a feasible orientation of $G$, and let $(e_1,\ldots,e_m)$ be a feasible flip sequence from $D/\bar X$ in $G/\bar X$. By inserting a possibly empty sequence of flips internal to $\bar X$ immediately before each $e_j$, we can obtain a feasible flip sequence from $D$ in $G$.
\end{claim}
\begin{proof}[Proof of Claim~\ref{cl:lift-first}]
Starting with $(D/\bar X,D/X)$, we construct the sequence in $G$ in the prescribed order $e_1,\ldots,e_m$. At the beginning of stage $j$, let $(P,Q)$ be the pair induced by the orientation so far. We maintain $P=(D/\bar X)^{e_1\cdots e_{j-1}}$, so the next prescribed flip $e_j$ is feasible in $P$. We will append $\sigma_j e_j$, where every edge of $\sigma_j$ is internal to $\bar X$. Only $e_j$ will appear in the restriction to $E(G/\bar X)$.
\begin{itemize}
\item If $e_j\notin B$, it is internal to $X$. Take $\sigma_j$ to be empty and flip $e_j$ in $G$. This gives the pair $(P^{e_j},Q)$, which agrees on $B$ and is feasible by Lemma~\ref{le:gluefeas}.
\item If $e_j\in B$, its flip is feasible from $P$ only if $k+1$ of the $2k+1$ edges of $B$ are directed across the cut in the same direction as $e_j$. Since $P$ and $Q$ agree on $B$, property~(\ref{prop:prepare}) at $x$ in $G/X$ gives a sequence $\sigma_j$ avoiding the edges at $x$ such that $\sigma_j e_j$ is feasible from $Q$. Append the flips of $\sigma_j$ in $G$, all internal to $\bar X$, and then flip $e_j$. The resulting pairs are
\[
 (P,Q)\ \xrightarrow{\ \sigma_j\ }\ (P,Q^{\sigma_j})\
       \xrightarrow{\ e_j\ }\ (P^{e_j},Q^{\sigma_j e_j}).
\]
During $\sigma_j$ the two orientations remain feasible and agree on $B$. The last flip reverses $e_j$ in both contractions, so they still agree on $B$. Lemma~\ref{le:gluefeas} gives feasibility in $G$ after every flip.
\end{itemize}
Thus the restriction of $\sigma_j e_j$ to $E(G/\bar X)$ is the single edge $e_j$ at every stage.
\end{proof}

For property~(\ref{prop:connect}), we will also need to lift a sequence prescribed in $G/X$ while restoring the initial orientation of $G/\bar X$.

\begin{claim}\label{cl:lift-cancel}
Let $D$ be a feasible orientation of $G$, and let $\beta$ be a feasible flip sequence from $D/X$ in $G/X$. If $\beta|_B$ reduces to the empty sequence, then there is a feasible flip sequence $\gamma$ from $D$ in $G$ such that
\begin{equation}\label{eq:liftsequence}
 \gamma|_{E(G/X)}=\beta,\qquad
 \gamma|_{E(G/\bar X)}\text{ reduces to the empty sequence}.
\end{equation}
In particular, the orientation $D^\gamma$ obtained by applying $\gamma$ to $D$ satisfies $(D^\gamma)/\bar X=D/\bar X$ and $(D^\gamma)/X=(D/X)^\beta$.
\end{claim}
\begin{proof}[Proof of Claim~\ref{cl:lift-cancel}]
Write $(P,Q)=(D/\bar X,D/X)$. We construct $\gamma$ satisfying \eqref{eq:liftsequence} by induction on the length of $\beta|_B$. If $\beta|_B$ is empty, take $\gamma=\beta$. Each flip is internal to $\bar X$, so $P$ stays fixed and $Q$ follows the feasible sequence $\beta$. Lemma~\ref{le:gluefeas} gives feasibility in $G$ at every step, and \eqref{eq:liftsequence} holds.

Now let $e$ be the first term of the nonempty sequence $\beta|_B$. Fix a reduction of $\beta|_B$ to the empty sequence and consider the occurrence of $e$ canceled with this first occurrence. The corresponding positions in $\beta$ give the decomposition
\[
 \beta=\beta_0\,e\,\beta_1\,e\,\beta_2 ,
\]
where the displayed occurrences of $e$ are the pair just chosen. No edge of $\beta_0$ belongs to $B$. Since only adjacent occurrences can be canceled, all terms between the paired occurrences cancel among themselves, and so do all terms after the pair. Thus $\beta_1|_B$ and $\beta_2|_B$ both reduce to the empty sequence and are shorter than $\beta|_B$. We lift $\beta_1$ and $\beta_2$ by induction, in that order. Figure~\ref{fig:paired} shows where the resulting sequences $\gamma_1,\gamma_2$ occur, with $\gamma_i'=\gamma_i|_{E(G/\bar X)}$ for $i=1,2$.

\begin{figure}[tbp]
\centering
\begin{tikzpicture}[x=1cm,y=1cm,font=\small]
  \foreach \x in {2.55,6.15}
    \filldraw[fill=black!6,draw=black!50,rounded corners=2pt]
      (\x-.26,-.2) rectangle (\x+.26,.95);
  \node[anchor=east] at (.25,.72) {From $P=D/\bar X$};
  \node[anchor=east] at (.25,.02) {From $Q=D/X$};
  \foreach \x/\topword/\bottomword in
    {1/{\text{--}}/{\beta_0},1.8/{\sigma}/{\text{--}},
     2.55/{e}/{e},4.35/{\gamma_1'}/{\beta_1},6.15/{e}/{e},
     7.12/{\sigma^{\rm rev}}/{\text{--}},8.23/{\gamma_2'}/{\beta_2}}
     {
       \node at (\x,.72) {$\topword$};
       \node at (\x,.02) {$\bottomword$};
     }
  \draw[thin] (2.55,-.33) -- (2.55,-.48) -- (6.15,-.48) -- (6.15,-.33);
  \node[anchor=north] at (4.35,-.50) {paired occurrences of $e$};
\end{tikzpicture}
\captionsetup{font=small}
\caption{The two rows give the flips of $\gamma$ applied to $P$ and $Q$, respectively, from left to right. A dash denotes an empty sequence.}
\label{fig:paired}
\end{figure}
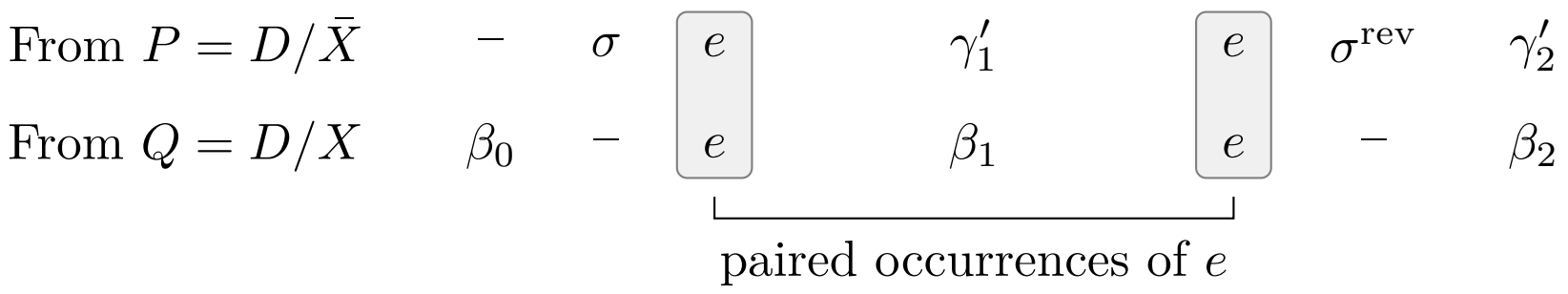

First perform $\beta_0$ inside $\bar X$. The first occurrence of $e$ is a feasible flip in $Q^{\beta_0}$, so $e$ is in the majority direction on $B$. Since $P$ agrees with $Q^{\beta_0}$ on $B$, property~(\ref{prop:prepare}) at $\bar x$ in $G/\bar X$ gives a sequence $\sigma$ internal to $X$ such that $\sigma e$ is feasible from $P$. Perform $\sigma$ and then flip $e$ in $G$. Lemma~\ref{le:gluefeas} gives feasibility throughout. The pair is now $(P^{\sigma e},Q^{\beta_0 e})$.

Apply the induction hypothesis to $\beta_1$ from $(P^{\sigma e},Q^{\beta_0 e})$, and let $\gamma_1$ be the resulting sequence in $G$. Since $\gamma_1|_{E(G/X)}=\beta_1$ and $\gamma_1'$ reduces to the empty sequence, the resulting pair is $(P^{\sigma e},Q_1)$, where $Q_1=Q^{\beta_0 e\beta_1}$. At the occurrence paired with the first $e$, flip $e$ and then perform $\sigma^{\rm rev}$.
\[
 (P^{\sigma e},Q_1)\ \xrightarrow{\ e\ }\ (P^\sigma,Q_1^e)\
      \xrightarrow{\ \sigma^{\rm rev}\ }\ (P,Q_1^e).
\]
In $G/X$, the orientation $Q_1^e=Q^{\beta_0 e\beta_1e}$ is feasible because $\beta_0 e\beta_1e$ is a prefix of the feasible sequence $\beta$ from $Q$. The flips in $\sigma^{\rm rev}$ are internal to $X$, so this orientation stays fixed during those flips. In $G/\bar X$, the sequence $e\,\sigma^{\rm rev}$ retraces the feasible sequence $\sigma e$ from $P$. Both contractions flip $e$ together and agree on $B$ throughout, so Lemma~\ref{le:gluefeas} gives feasibility in $G$.

Finally, apply the induction hypothesis to $\beta_2$ from $(P,Q_1^e)$ and let $\gamma_2$ be the resulting sequence in $G$. The flips just described form the following feasible sequence from $D$.
\[
 \gamma=\beta_0\,\sigma\,e\,\gamma_1\,e\,\sigma^{\rm rev}\,\gamma_2 .
\]
The restriction of $\gamma$ to $E(G/X)$ is $\beta_0\,e\,\beta_1\,e\,\beta_2=\beta$. Its restriction to $E(G/\bar X)$ is $\sigma\,e\,\gamma_1'\,e\,\sigma^{\rm rev}\,\gamma_2'$. By induction, $\gamma_1'$ and $\gamma_2'$ reduce to the empty sequence. The two occurrences of $e$ then cancel, and $\sigma$ cancels with its reverse. This proves \eqref{eq:liftsequence}.

It remains to identify the final orientations. By \eqref{eq:liftsequence}, the flips in $G/X$ take $Q$ to $Q^\beta$, and those in $G/\bar X$ reduce to the empty sequence and hence return $P$ to itself. Thus $(D^\gamma)/X=(D/X)^\beta$ and $(D^\gamma)/\bar X=D/\bar X$.
\end{proof}

\medskip\noindent\textbf{Property~\textup{(\ref{prop:prepare})} in $G$.}\enspace
Let $D$ be a feasible orientation of $G$ and $e$ the specified edge at $r$. Since $D$ and $D/\bar X$ agree at $r$, property~(\ref{prop:prepare}) at $r$ in $G/\bar X$ gives a feasible sequence ending with $e$ whose earlier flips avoid $r$. Apply Claim~\ref{cl:lift-first} to this sequence starting from $D$. All inserted flips, including those preparing $e$, are internal to $\bar X$ and hence avoid $r\in X$. The last flip is $e$, as required.

\medskip\noindent\textbf{Property~\textup{(\ref{prop:connect})} in $G$.}\enspace
Let $D$ and $D'$ be feasible orientations of $G$ agreeing on $B_r$. By property~(\ref{prop:connect}) at $r$ in $G/\bar X$, there is a feasible sequence from $D/\bar X$ to $D'/\bar X$ whose restriction to $B_r$ reduces to the empty sequence. Apply Claim~\ref{cl:lift-first} to this sequence starting from $D$, and let $\widehat D$ denote the orientation of $G$ reached by the resulting flips. Then $\widehat D/\bar X=D'/\bar X$. All inserted flips are internal to $\bar X$, so the restriction to $B_r$ still reduces to the empty sequence.

Now $\widehat D/X$ and $D'/X$ agree on the edges at $x$ because both agree with $D'/\bar X$ on $B$. Property~(\ref{prop:connect}) at $x$ in $G/X$ gives a feasible sequence $\beta$ from $\widehat D/X$ to $D'/X$ such that $\beta|_B$ reduces to the empty sequence. Apply Claim~\ref{cl:lift-cancel} to lift $\beta$ to a feasible sequence $\gamma$ from $\widehat D$. Since $B_r\subseteq E(G/\bar X)$, $\gamma|_{B_r}$ also reduces to the empty sequence. The final pair is $(\widehat D/\bar X,D'/X)=(D'/\bar X,D'/X)$, which determines $D'$ by Lemma~\ref{le:gluefeas}. Concatenating the two stages gives the required sequence from $D$ to $D'$.
\end{proof}

\subsection{Identifying two vertices joined by parallel edges}
A second contraction is needed before we can round the vertex degrees in Section~\ref{sec:round}. Identifying two vertices joined by parallel edges removes the constraints from cuts that separate them.
\begin{lemma}\label{le:bundle}
Let $G$ be a $(2k+1)$-edge-connected graph with a vertex $r$ of degree $2k+1$. Let $u$ and $v$ be distinct vertices of $G$ other than $r$, and let $B$ be the set of all edges joining $u$ and $v$. Suppose that $|B|\ge k$. Put $X=\{u,v\}$ and let $G'=G/X$ be obtained by identifying $u$ and $v$ and deleting the resulting loops. If properties~(\ref{prop:prepare}) and~(\ref{prop:connect}) hold for $G'$ at $r$, then both hold for $G$ at $r$.
\end{lemma}
\begin{proof}
An orientation of $G'$ specifies the direction of every edge of $G-B$. We first determine which choices of directions on $B$ give a feasible orientation of $G$. We will also need this criterion after deleting one edge outside $B$.

\begin{claim}\label{cl:bundle-interval}
Let $F\subseteq E(G)\setminus B$ with $|F|\le1$, and let $J$ be an orientation of $(G-F)-B$ such that $J/X$ is feasible in $G'-F$. Then $J$ extends to a feasible orientation of $G-F$. More precisely, an extension in which exactly $j$ edges of $B$ are directed from $u$ to $v$ is feasible if and only if
\begin{equation}\label{eq:bundle}
 \lambda_J(u,v)+j\ \ge\ k
 \qquad\text{and}\qquad
 \lambda_J(v,u)+(|B|-j)\ \ge\ k .
\end{equation}
\end{claim}
\begin{proof}[Proof of Claim~\ref{cl:bundle-interval}]
Let $D$ be an extension of $J$ in which exactly $j$ edges of $B$ are directed from $u$ to $v$. If a nonempty proper set $Y\subsetneq V$ does not separate $u$ and $v$, its cut is preserved by contraction. Hence $\out_D(Y)=\out_J(Y)\ge k$ by feasibility of $J/X$. If $u\in Y$ and $v\notin Y$, exactly $j$ edges of $B$ leave $Y$. If $v\in Y$ and $u\notin Y$, exactly $|B|-j$ edges of $B$ leave $Y$. Taking the minimum over $Y$ in each case gives
\[
 \lambda_D(u,v)=\lambda_J(u,v)+j,\qquad
 \lambda_D(v,u)=\lambda_J(v,u)+|B|-j .
\]
Thus $D$ is feasible exactly when \eqref{eq:bundle} holds.

It remains to find an integer $j$ with
\[
 \max\{0,k-\lambda_J(u,v)\}\le j\le
 \min\{|B|,\,|B|-k+\lambda_J(v,u)\}.
\]
All four bounds are integers. Since $|B|\ge k$, $\lambda_J(u,v)\ge0$, and $\lambda_J(v,u)\ge0$, it suffices to show that $k-\lambda_J(u,v)\le |B|-k+\lambda_J(v,u)$, or equivalently that
\[
 \lambda_J(u,v)+\lambda_J(v,u)\ge 2k-|B|.
\]
Choose $S$ attaining $\lambda_J(u,v)$ and $T$ attaining $\lambda_J(v,u)$. Thus $u\in S\setminus T$ and $v\in T\setminus S$. If $T=\bar S$, then
\[
 \lambda_J(u,v)+\lambda_J(v,u)
 =\out_J(S)+\out_J(\bar S)=d_{G-F}(S)-|B|\ge 2k-|B|,
\]
since deleting at most one edge from $G$ leaves every cut with at least $2k$ edges.

If $T\ne\bar S$, then $S\cap T\ne\emptyset$ or $S\cup T\ne V$. The intersection contains neither $u$ nor $v$, and the union contains both. Feasibility of $J/X$ in $G'-F$ therefore gives $\out_J(S\cap T)\ge k$ if $S\cap T\ne\emptyset$, and $\out_J(S\cup T)\ge k$ if $S\cup T\ne V$. At least one of these bounds applies. By submodularity,
\[
 \lambda_J(u,v)+\lambda_J(v,u)
 =\out_J(S)+\out_J(T)
 \ge \out_J(S\cap T)+\out_J(S\cup T)
 \ge k\ge 2k-|B| . \qedhere
\]
\end{proof}

For $F$ and $J$ as in Claim~\ref{cl:bundle-interval}, let $I(J)$ be the set of integers $0\le j\le |B|$ satisfying \eqref{eq:bundle}. These are exactly the possible numbers of edges of $B$ directed from $u$ to $v$ in a feasible extension of $J$. The two inequalities in \eqref{eq:bundle} give a lower and an upper bound on $j$, and the claim guarantees that $I(J)$ is nonempty. We use this interval to lift a flip sequence from $G'$ to $G$.

\begin{claim}\label{cl:bundle-lift}
Let $D$ be a feasible orientation of $G$, and let $(e_1,\ldots,e_m)$ be a feasible flip sequence from $D/X$ in $G'$. By inserting a possibly empty sequence of flips in $B$ immediately before each $e_i$, we can obtain a feasible flip sequence from $D$ in $G$.
\end{claim}
\begin{proof}[Proof of Claim~\ref{cl:bundle-lift}]
Starting from $D$, suppose we have performed the first $i-1$ prescribed flips, together with the flips inserted before them. Let $J$ be the current orientation of $G-B$. Its contraction $J/X$ is the prescribed orientation just before $e_i$, so both $J/X$ and $J^{e_i}/X$ are feasible in $G'$. We will find an integer $j^*\in I(J)\cap I(J^{e_i})$.

Deleting $e_i$ from either of these orientations gives $(J-e_i)/X$. For every nonempty proper set $Y$ of vertices of $G'$, we have
\[
 \out_{(J-e_i)/X}(Y)=
 \min\{\out_{J/X}(Y),\out_{J^{e_i}/X}(Y)\}\ge k .
\]
Indeed, if $e_i$ crosses the cut, it leaves $Y$ in exactly one of the two orientations. Thus $(J-e_i)/X$ is feasible in $G'-e_i$. By Claim~\ref{cl:bundle-interval} with $F=\{e_i\}$, we can extend $J-e_i$ to a feasible orientation of $G-e_i$. Let $j^*$ be the number of edges of $B$ directed from $u$ to $v$ in this extension. Reinserting $e_i$ in either direction gives feasible extensions of $J$ and $J^{e_i}$ with the same directions on $B$. Hence $j^*\in I(J)\cap I(J^{e_i})$.

Let $j$ be the current number of edges of $B$ directed from $u$ to $v$. If $j<j^*$, flip $j^*-j$ edges directed from $v$ to $u$. If $j>j^*$, flip $j-j^*$ edges directed from $u$ to $v$. Every intermediate value lies in $I(J)$, so each flip is feasible. Now flip $e_i$. Exactly $j^*$ edges of $B$ are still directed from $u$ to $v$, and $j^*\in I(J^{e_i})$, so this flip is feasible as well (Figure~\ref{fig:bundle-counts}). Repeating this construction for $i=1,\ldots,m$ gives the required sequence.
\end{proof}
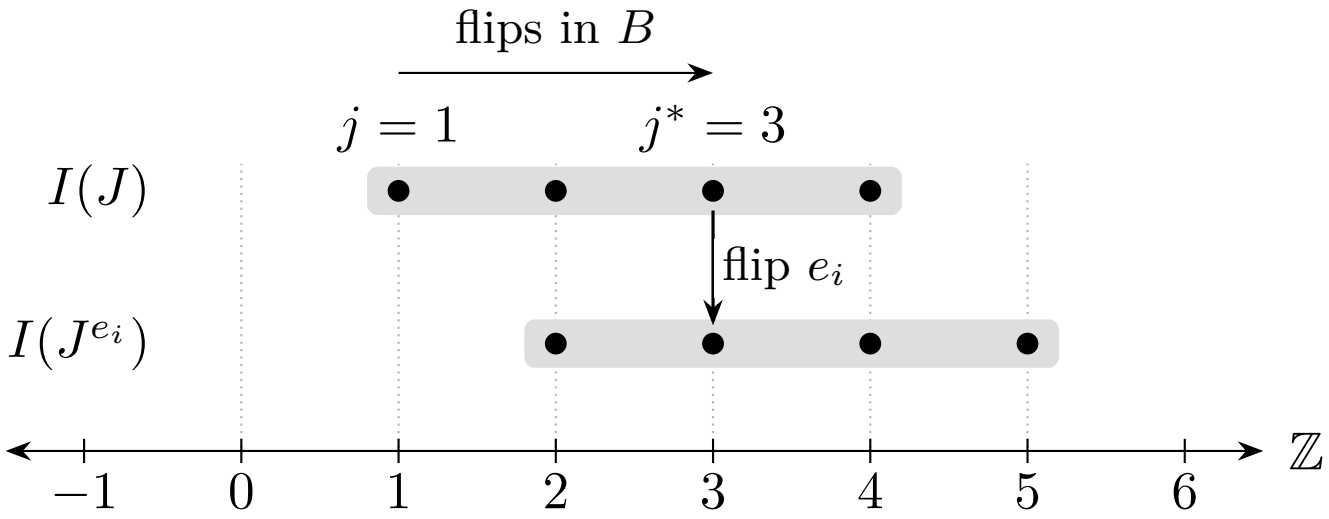
\begin{figure}[tbp]
\centering
\begin{tikzpicture}[x=1.04cm,y=1cm,font=\small]
  \foreach \x in {0,...,5}
    \draw[black!30,densely dotted] (\x,.02)--(\x,1.90);
  \foreach \x/\y/\w in {1/1.72/4,2/.71/5}
    \fill[black!13,rounded corners=2pt] (\x-.20,\y-.16) rectangle (\w+.20,\y+.16);
  \node[anchor=east] at (-.45,1.72) {$I(J)$};
  \node[anchor=east] at (-.45,.71) {$I(J^{e_i})$};
  \foreach \x in {1,2,3,4} \fill (\x,1.72) circle (2.05pt);
  \foreach \x in {2,3,4,5} \fill (\x,.71) circle (2.05pt);
  \draw[{Stealth[length=1.7mm]}-{Stealth[length=1.7mm]}] (-1.50,0)--(6.50,0);
  \foreach \x in {-1,...,6} {
    \draw (\x,.08)--(\x,-.08);
    \node[below,inner sep=2pt] at (\x,-.08) {$\x$};
  }
  \node[right] at (6.53,0) {$\mathbb Z$};
  \node[above,inner sep=2pt] at (1,1.90) {$j=1$};
  \node[above,inner sep=2pt] at (3,1.90) {$j^*=3$};
  \draw[-{Stealth[length=1.7mm]}] (1,2.50)--node[above] {\footnotesize flips in $B$} (3,2.50);
  \draw[-{Stealth[length=1.7mm]},semithick] (3,1.59)--node[right,fill=white,inner sep=1.5pt] {\footnotesize flip $e_i$} (3,.83);
\end{tikzpicture}
\captionsetup{font=footnotesize}
\caption{The integer $j$ is the number of edges of $B$ directed from $u$ to $v$. With $|B|=5$, two flips in $B$ increase $j$ from $1$ to $j^*=3$. The flip of $e_i$ is feasible at $3\in I(J)\cap I(J^{e_i})$.}
\label{fig:bundle-counts}
\end{figure}

\medskip\noindent\textbf{Property~\textup{(\ref{prop:prepare})} in $G$.}\enspace
Let $D$ be a feasible orientation of $G$, and let $e$ be the specified edge at $r$. Each cut in $D/X$ has the same outgoing edges as its preimage in $D$, so $D/X$ is feasible. Since $r\notin X$, the edges at $r$ retain their directions. Apply property~(\ref{prop:prepare}) to $D/X$ in $G'$ to obtain a sequence avoiding $r$ followed by $e$. Lift the entire sequence from $D$ by Claim~\ref{cl:bundle-lift}. Every inserted flip belongs to $B$ and therefore avoids $r$, and the last flip reverses $e$.

\medskip\noindent\textbf{Property~\textup{(\ref{prop:connect})} in $G$.}\enspace
Let $D_0$ and $D_1$ be feasible orientations of $G$ agreeing at $r$. Their contractions $D_0/X,D_1/X$ are feasible and agree at $r$. By property~(\ref{prop:connect}) in $G'$, they are joined by a feasible sequence whose restriction to $B_r$ reduces to the empty sequence. Lift this sequence from $D_0$ by Claim~\ref{cl:bundle-lift} and call the resulting orientation $\widehat D$. Then $\widehat D/X=D_1/X$, so $\widehat D$ and $D_1$ agree outside $B$. The restriction of the lifted sequence to $B_r$ still reduces to the empty sequence because all inserted flips avoid $r$.

To correct the directions of the individual edges of $B$, we first choose an orientation of $G'$ whose feasible extensions to $G$ realize two consecutive values of $j$. Pick $f\in B$. Since $G-f$ is $2k$-edge-connected, Nash-Williams' theorem gives a feasible orientation of $G-f$. Let $J$ be its restriction to $G-B$. Reinserting $f$ in either direction gives two feasible extensions of $J$ to $G$. The numbers of edges of $B$ directed from $u$ to $v$ in these extensions differ by one, so $I(J)$ contains two consecutive integers.

By Lemma~\ref{le:specified-root}, the two properties assumed for $G'$ at $r$ imply that its edge-flip graph is connected. Take a feasible sequence $\tau$ from $\widehat D/X=D_1/X$ to $J/X$ in $G'$. Apply Claim~\ref{cl:bundle-lift} to $\tau$ starting from $\widehat D$ and from $D_1$. Write $\alpha_0$ and $\alpha_1$ for the lifted sequences and $D'_0=\widehat D^{\alpha_0}$ and $D'_1=D_1^{\alpha_1}$ for their final orientations.

Since $D'_0/X=D'_1/X=J/X$, both $D'_0$ and $D'_1$ extend $J$. Let $j$ be the number of edges of $B$ directed from $u$ to $v$ in $D'_1$. Starting from $D'_0$, flip edges of $B$ one at a time to reach $j$, moving one unit closer at each flip and thus staying in $I(J)$. Among the edges that still disagree with $D'_1$, equally many are directed each way. Pair them so that each pair consists of one edge in each direction. Since $I(J)$ is an integer interval containing $j$ and at least one other integer, it contains $j+1$ or $j-1$. If $j+1\in I(J)$, flip the edge directed from $v$ to $u$ first in each pair. Otherwise flip the edge directed from $u$ to $v$ first. After both flips, exactly $j$ edges of $B$ are again directed from $u$ to $v$. This gives a feasible sequence $\eta$ from $D'_0$ to $D'_1$.

The sequence from $\widehat D$ to $D_1$ is
\[
 \widehat D\ \xrightarrow{\ \alpha_0\ }\ D'_0\
 \xrightarrow{\ \eta\ }\ D'_1\
 \xrightarrow{\ \alpha_1^{\rm rev}\ }\ D_1 .
\]
We have $\alpha_0|_{B_r}=\alpha_1|_{B_r}=\tau|_{B_r}$, since every inserted flip is in $B$. Also $\eta|_{B_r}$ is empty. The restriction of $\alpha_0\eta\alpha_1^{\rm rev}$ to $B_r$ therefore consists of $\tau|_{B_r}$ followed by its reverse. Prepending the sequence from $D_0$ to $\widehat D$ proves property~(\ref{prop:connect}).
\end{proof}

\subsection{The graphs left by the reductions}\label{sec:reduced-graphs}
In the induction on $|V|$, we apply Lemmas~\ref{le:glue} and~\ref{le:bundle} recursively as long as either reduction is available. Each contraction produces a $(2k+1)$-edge-connected graph with fewer vertices. The roots in the smaller graphs are either the original $r$ or vertices obtained by contracting one side of a cut of size $2k+1$. In each case their degree is $2k+1$. It therefore suffices to prove properties~(\ref{prop:prepare}) and~(\ref{prop:connect}) when neither reduction applies.

Consider such a rooted graph. By Lemma~\ref{le:glue}, it has no nontrivial cut of size $2k+1$. \phantomsection\label{obs:two-vertex-edges}To see what Lemma~\ref{le:bundle} implies for a pair $X=\{u,v\}$, observe that if $d(X)=2k+2$, then the number of edges joining $u$ and $v$ is
\[
 i(X)=\frac{d_u+d_v-d(X)}{2}\ge \frac{2(2k+1)-(2k+2)}{2}=k .
\]
If $r\notin X$, Lemma~\ref{le:bundle} would then allow us to identify $u$ and $v$. Thus, when $|V|\ge4$, every two-element set avoiding $r$ defines a nontrivial cut of size at least $2k+3$.

We call a rooted graph $(G,r)$ \emph{reduced} if it satisfies the following degree and cut conditions. The last condition is imposed only when $|V|\ge4$.
\begin{subequations}\label{eq:primitive}
\begin{align}
 d_r  &=2k+1, \label{eq:root-degree}\\
 d_v  &\ge 2k+1 && (v\in V), \label{eq:min-degree}\\
 d(X) &\ge 2k+2 && (X\subseteq V,\ 2\le |X|\le |V|-2), \label{eq:nontrivial-cut}\\
 d(X) &\ge 2k+3 && (X\subseteq V\setminus\{r\},\ |X|=2). \label{eq:pair-cut}
\end{align}
\end{subequations}
For $|V|=3$, the only two-element set avoiding $r$ is $V\setminus\{r\}$, whose cut has size $d_r=2k+1$.

From Section~\ref{sec:round} through Section~\ref{sec:cycle-lemma}, we assume that $k\ge2$ and $(G,r)$ is a reduced rooted graph.

\section{An orientation with slack on every nontrivial cut}\label{sec:round}
In this section we construct an orientation of a reduced rooted graph $(G,r)$ with at least $k+1$ edges in each direction across every nontrivial cut. Nash-Williams' theorem~\cite{nw} gives an orientation in which the indegree and outdegree at each vertex differ by at most one and, for each ordered pair $(u,v)$ of distinct vertices, the directed edge-connectivity from $u$ to $v$ is at least half their undirected edge-connectivity, rounded down. In particular, suppose that $u$ and $v$ both have degree at least $2k+2$. Every nontrivial cut separating them has size at least $2k+2$ by \eqref{eq:nontrivial-cut}, and the same bound holds for the cuts at $u$ and $v$, so the theorem gives at least $k+1$ edges in each direction across every such cut. The remaining nontrivial cuts have one side consisting entirely of vertices of degree $2k+1$. The next proposition attains the same bound on all these cuts simultaneously.
\begin{samepage}
\begin{proposition}\label{pr:round}
Let $k\ge2$, and let $(G,r)$ be a reduced rooted graph. Then $G$ has an orientation $D^\ast$ such that
\begin{alignat}{2}
 & \lfloor d_v/2\rfloor\le \out_{D^\ast}(v)\le\lceil d_v/2\rceil
 &&\qquad(v\in V),\label{eq:box}\\
 & \out_{D^\ast}(X)\ge k+1
 &&\qquad(X\subseteq V,\ 2\le |X|\le |V|-2).\label{eq:strict}
\end{alignat}
\end{proposition}
\end{samepage}
Applying \eqref{eq:strict} to $\bar X$ gives $\inn_{D^\ast}(X)=\out_{D^\ast}(\bar X)\ge k+1$ as well. Hence reversing a single edge of $D^\ast$ preserves the lower bound $k$ on every nontrivial cut. On singleton cuts, \eqref{eq:box} guarantees at least $k$ edges each way, with equality in one direction at $r$ because $d_r=2k+1$. In particular, $D^\ast$ is feasible, and every directed cut of size $k$ has a singleton side. Reversing $D^\ast$ preserves these properties and both bounds.

Fukunaga~\cite{fukunaga} also studied orientations subject to connectivity requirements on vertex sets. His bounds concern the edge-connectivity retained between prescribed pairs of disjoint sets and do not apply directly to the simultaneous degree and cut requirements of Proposition~\ref{pr:round}.

To construct the orientation in Proposition~\ref{pr:round}, we will first find its outdegree vector. Let $\mathbf d=(d_v)_{v\in V}$ be the degree vector of $G$. For $q\in\mathbb R^V$ with $q(V)=|E|$, put
\[
 \out_q(X)=q(X)-i(X),\qquad
 \inn_q(X)=d(X)-\out_q(X)=\out_q(\bar X)
 \qquad(X\subseteq V).
\]
These expressions extend \eqref{eq:degree} to fractional outdegrees. The identity $\inn_q(X)=\out_q(\bar X)$ lets us state the cut inequalities for $q$ using only $\out_q$, as in \eqref{eq:strict}. If each edge contributes a total of one unit to its two endpoints and $q(v)$ is the total assigned to $v$, then the edges internal to $X$ account for $i(X)$ units of $q(X)$. Thus $\out_q(X)$ counts the weight that the cut edges assign to their endpoints in $X$. The function $\out_q$ is submodular because $q(X)$ is modular and $i$ is supermodular. Taking complements shows that $\inn_q$ is submodular as well. Replacing $q$ by $\mathbf d-q$ gives $\out_{\mathbf d-q}=\inn_q$ and $\inn_{\mathbf d-q}=\out_q$. The next lemma recalls Hakimi's criterion~\cite{hakimi} for realizing prescribed outdegrees and gives its consequence for \eqref{eq:box} and~\eqref{eq:strict}.

\begin{lemma}\label{le:realize-q}
Let $G=(V,E)$ be a graph and let $q\in\mathbb Z^V$ satisfy $q(V)=|E|$. Then $G$ has an orientation with outdegree vector $q$ if and only if $q(X)\ge i(X)$ for all $X\subseteq V$. Moreover, $q$ is the outdegree vector of an orientation $D^\ast$ satisfying \eqref{eq:box} and~\eqref{eq:strict} if and only if
\begin{alignat}{2}
 & \lfloor d_v/2\rfloor \le q(v)\le \lceil d_v/2\rceil
 &&\qquad(v\in V),\tag{$\ref*{eq:box}'$}\label{eq:q-box}\\
 & \out_q(X)\ge k+1
 &&\qquad(X\subseteq V,\ 2\le |X|\le |V|-2).\tag{$\ref*{eq:strict}'$}\label{eq:q-strict}
\end{alignat}
\end{lemma}
\begin{proof}
Necessity follows from \eqref{eq:degree}. For sufficiency, suppose $q(X)\ge i(X)$ for every $X$. In particular $q(v)\ge0$ for every vertex. We assign each edge one of its endpoints as its tail, using each vertex $v$ exactly $q(v)$ times.

Form a bipartite graph with one vertex on the left for each $e\in E$ and $q(v)$ copies on the right of each vertex $v\in V$. Join $e$ to all copies of its endpoints. For $F\subseteq E$, let $X$ be the set of endpoints of edges in $F$. The number of neighbors of $F$ is $q(X)\ge i(X)\ge|F|$. Hall's theorem~\cite{hall} gives a matching covering $E$. Since the two sides both have size $|E|$, it covers all the copies as well. Assigning each edge its matched endpoint as tail realizes $q$.

For the second assertion, \eqref{eq:degree} gives $\out_D(X)=\out_q(X)$ and $\inn_D(X)=\inn_q(X)$ for every $X\subseteq V$ whenever $D$ has outdegree vector $q$. It remains to check that \eqref{eq:q-box} and~\eqref{eq:q-strict} imply realizability. For a nontrivial cut, \eqref{eq:q-strict} gives $\out_q(X)\ge0$. For each $v\in V$, \eqref{eq:q-box} gives $\out_q(\{v\})=q(v)\ge0$ and $\out_q(V\setminus\{v\})=d_v-q(v)\ge0$. Also $\out_q(\emptyset)=\out_q(V)=0$. Thus $q(X)\ge i(X)$ for all $X$, and the first assertion applies.
\end{proof}

\begin{proof}[Proof of Proposition~\ref{pr:round}]
\renewcommand{\theclaim}{\getrefnumber{pr:round}.\arabic{claim}}
If $|V|\le3$, there is no nontrivial cut, so \eqref{eq:strict} is vacuous. Nash-Williams' theorem~\cite{nw} gives an orientation satisfying \eqref{eq:box}. Assume henceforth that $|V|\ge4$. By Lemma~\ref{le:realize-q}, it suffices to find an integral vector $q$ of total $|E|$ satisfying \eqref{eq:q-box} and~\eqref{eq:q-strict}.

Start with $q=\mathbf d/2$. Then $q(V)=|E|$ and $\out_q(X)=\inn_q(X)=d(X)/2$ for every $X\subseteq V$. Thus \eqref{eq:q-box} holds at every vertex, and \eqref{eq:q-strict} follows from \eqref{eq:nontrivial-cut}. We keep $q$ half-integral and preserve its total and both bounds. Claims~\ref{cl:round-side-size}--\ref{cl:round-two} show that, as long as more than six entries are fractional, two entries can be rounded in opposite directions. For the remaining entries, Claim~\ref{cl:round-signs} selects rounding directions that preserve all tight cut inequalities. Claim~\ref{cl:round-remaining} shows that the same directions respect the other cut inequalities.

Let $V_{\mathrm{frac}}=\{v\in V:q(v)\notin\mathbb Z\}$ be the vertices whose current entries are fractional. By \eqref{eq:q-box}, each $v\in V_{\mathrm{frac}}$ has odd degree and $q(v)=d_v/2$. Since $q(V)$ is integral, $|V_{\mathrm{frac}}|$ is even. Put
\[
 \mathcal T=\{X\subseteq V:2\le |X|\le |V|-2,\ \out_q(X)=k+1\}.
\]
In the proof of this proposition, tightness refers to equality in \eqref{eq:q-strict} for the current vector $q$. For $X\in\mathcal T$, the equality $q(X)=i(X)+k+1$ implies that $|X\cap V_{\mathrm{frac}}|$ is even. The complementary side $\bar X$ also contains an even number of fractional vertices.

If one side of a nontrivial cut has two vertices, deleting either vertex from that side gives a singleton, to which \eqref{eq:q-strict} does not apply. Tight cuts with a two-vertex side therefore require separate consideration. We partition $\mathcal T$ into the two families
\[
 \mathcal T_1=\{X\in\mathcal T:d(X)=2k+2,\ \min\{|X|,|\bar X|\}=2\},
 \qquad \mathcal T_0=\mathcal T\setminus\mathcal T_1 .
\]
If $|X|=2$ and $d(X)=2k+2$, then $\out_q(X),\out_q(\bar X)\ge k+1$ by \eqref{eq:q-strict}. Since $\out_q(X)+\out_q(\bar X)=2k+2$, both $X$ and $\bar X$ belong to $\mathcal T_1$. By parity, either both vertices of $X$ are fractional or neither is. Define
\[
 V_{\mathrm{pair}}=\bigcup\{X\in\mathcal T_1:|X|=2,\ X\subseteq V_{\mathrm{frac}}\}.
\]
For every cut represented in $\mathcal T_1$, a two-element side is therefore disjoint from $V_{\mathrm{frac}}$ or contained in $V_{\mathrm{pair}}$. It follows that each member of $\mathcal T_1$ contains all or none of $V_{\mathrm{frac}}\setminus V_{\mathrm{pair}}$.

Every pair in the union defining $V_{\mathrm{pair}}$ contains $r$ by \eqref{eq:pair-cut}, and its vertices are joined by at least $k$ edges, by the \hyperref[obs:two-vertex-edges]{two-vertex calculation in Section~\ref*{sec:reduced-graphs}}. Since $d_r=2k+1<3k$, there are at most two such pairs. Thus $V_{\mathrm{pair}}$ is empty, is one pair, or consists of three vertices $r,u,v$ from the pairs $\{r,u\}$ and $\{r,v\}$.

For cuts represented in $\mathcal T_0$, we will need to apply \eqref{eq:q-strict} after removing a fractional vertex from either side. The following claim ensures that the remaining side still has at least two vertices.
\begin{claim}\label{cl:round-side-size}
Let $X\in\mathcal T_0$. If $X$ contains a fractional vertex, then $|X|\ge3$. If $\bar X$ contains a fractional vertex, then $|\bar X|\ge3$.
\end{claim}
\begin{proof}[Proof of Claim~\ref{cl:round-side-size}]
Suppose that one side consists of two vertices, $u$ and $v$, at least one of which is fractional. By parity, both $u$ and $v$ are fractional. Thus $q(u)=d_u/2$ and $q(v)=d_v/2$, which gives
\[
 \out_q(\{u,v\})=\frac{d_u+d_v}{2}-i(\{u,v\})
 =\frac{d(X)}{2}=\inn_q(\{u,v\}).
\]
Whether $\{u,v\}=X$ or $\{u,v\}=\bar X$, it follows that $k+1=\out_q(X)=d(X)/2$. Thus $d(X)=2k+2$ and $X\in\mathcal T_1$, contradicting $X\in\mathcal T_0$.
\end{proof}

We next describe how members of $\mathcal T_0$ intersect on the fractional vertices. We include $V$ in the statement so that the same claim applies to all the sets used in the rounding argument.

\begin{claim}\label{cl:round-intersections}
Let $Y,Z\in\mathcal T_0\cup\{V\}$. At least one of the following three conditions holds.
\begin{enumerate}
\item $Y\cap Z$ contains no fractional vertex.
\item $Y\cup Z$ contains every fractional vertex.
\item $Y\cap Z$ belongs to $\mathcal T$.
\end{enumerate}
In all cases, each of $Y\cap Z$, $Y\cap\bar Z$, $\bar Y\cap Z$, and $\bar Y\cap\bar Z$ contains an even number of fractional vertices.
\end{claim}
\begin{proof}[Proof of Claim~\ref{cl:round-intersections}]
Every member of $\mathcal T_0\cup\{V\}$ contains an even number of fractional vertices, as does its complement. Each of $Y,\bar Y,Z,\bar Z$ is the disjoint union of two of the four regions in the statement, so the numbers of fractional vertices in the four regions have the same parity. Under the first condition $Y\cap Z$ contains none, and under the second condition $\bar Y\cap\bar Z$ contains none. In either case all four numbers are even. In particular, the second condition applies whenever $Y=V$ or $Z=V$.

Suppose now that the first two conditions fail. Then $Y,Z\in\mathcal T_0$, and both $Y\cap Z$ and $\bar Y\cap\bar Z$ then contain a fractional vertex. We first show that $Y\cap Z$ has at least two vertices. Suppose to the contrary that $Y\cap Z=\{v\}$. Then $v$ is fractional, so $q(v)=d_v/2$ and $d_v$ is odd. Since $Y\in\mathcal T_0$ contains $v$, Claim~\ref{cl:round-side-size} gives $|Y|\ge3$. Thus $Y\setminus\{v\}$ defines a nontrivial cut, and \eqref{eq:q-strict} gives $\out_q(Y\setminus\{v\})\ge k+1=\out_q(Y)$. It follows that
\[
 i(Y)-i(Y\setminus\{v\})
 =q(v)+\out_q(Y\setminus\{v\})-\out_q(Y)\ge d_v/2 .
\]
The left-hand side is the number of edges joining $v$ to $Y\setminus\{v\}$. It is an integer and $d_v$ is odd, so it is strictly greater than $d_v/2$. Applying the same argument to $Z$ gives more than $d_v/2$ edges joining $v$ to $Z\setminus\{v\}$. These two sets of edges are disjoint because $Y\cap Z=\{v\}$, contradicting the degree of $v$.

To exclude $\bar Y\cap\bar Z=\{v\}$, apply the same argument to $\bar Y$ and $\bar Z$ with $\inn_q$ in place of $\out_q$. Indeed, such a $v$ is fractional, and Claim~\ref{cl:round-side-size} gives $|\bar Y|,|\bar Z|\ge3$. For $\bar Y$ the inequalities used above become
\[
 \inn_q(\bar Y\setminus\{v\})=\out_q(Y\cup\{v\})
 \ge k+1=\out_q(Y)=\inn_q(\bar Y).
\]
Since $\inn_q=\out_{\mathbf d-q}$ and $d_v-q(v)=d_v/2$, more than $d_v/2$ edges join $v$ to $\bar Y\setminus\{v\}$. The same holds for $\bar Z\setminus\{v\}$, giving the same contradiction.

We have proved that $|Y\cap Z|\ge2$ and $|\bar Y\cap\bar Z|\ge2$. Hence $Y\cap Z$ and $Y\cup Z$ both define nontrivial cuts. Submodularity and \eqref{eq:q-strict} give
\[
 2(k+1)=\out_q(Y)+\out_q(Z)
 \ge\out_q(Y\cap Z)+\out_q(Y\cup Z)\ge2(k+1).
\]
In particular $\out_q(Y\cap Z)=k+1$, proving the third condition. Since $Y\cap Z\in\mathcal T$, it contains an even number of fractional vertices. By the parity observation at the start of the proof, so do the other three regions.
\end{proof}

We use Claim~\ref{cl:round-intersections} to find two fractional vertices that belong to exactly the same tight sets. The bound in the next claim compares the vertices outside $V_{\mathrm{pair}}$ with those inside it.
\begin{claim}\label{cl:round-two}
If $|V_{\mathrm{frac}}|>2|V_{\mathrm{pair}}|$, there are distinct $a,b\in V_{\mathrm{frac}}$ such that the vector obtained by increasing $q(a)$ by $1/2$ and decreasing $q(b)$ by $1/2$, with all other entries fixed, has total $|E|$ and satisfies \eqref{eq:q-box} and~\eqref{eq:q-strict}.
\end{claim}
\begin{proof}[Proof of Claim~\ref{cl:round-two}]
Put $R=V_{\mathrm{frac}}\setminus V_{\mathrm{pair}}$. The hypothesis says $|R|>|V_{\mathrm{pair}}|$. It suffices to find distinct $a,b\in R$ that no member of $\mathcal T_0$ separates. Indeed, each member of $\mathcal T_1$ contains all or none of $R$, so no tight set separates $a$ and $b$. Increase $q(a)$ by $1/2$ and decrease $q(b)$ by $1/2$. Both entries become integers within \eqref{eq:q-box}. Their changes cancel in $q(V)$ and in $\out_q(X)=q(X)-i(X)$ for every $X\in\mathcal T$. Each remaining inequality in \eqref{eq:q-strict} has slack at least $1/2$ by half-integrality, and its left-hand side decreases by at most $1/2$.

Suppose, to the contrary, that $\mathcal T_0$ separates every pair of distinct vertices of $R$. Let $\mathcal S$ be the family of subsets of $V_{\mathrm{frac}}$ obtained by taking symmetric differences of members of
\[
 \{Y\cap V_{\mathrm{frac}}:Y\in\mathcal T_0\cup\{V\}\}.
\]
We include the empty symmetric difference $\emptyset$ and write $A\triangle B=(A\setminus B)\cup(B\setminus A)$. We will bound $|\mathcal S|$ from below by restricting its members to $R$ and from above by applying the Eventown theorem on $V_{\mathrm{frac}}$.

\medskip\noindent\textbf{The lower bound $|\mathcal S|\ge 2^{|R|}$.}\enspace
It suffices to show that $\mathcal S|_R=\{A\cap R:A\in\mathcal S\}$ contains every subset of $R$. Taking $Y=V$ gives $R\in\mathcal S|_R$. Since $\mathcal S|_R$ is closed under symmetric difference, it is also closed under complements in $R$.

We first show that $\mathcal S|_R$ is closed under intersection. Since intersection distributes over symmetric difference, it suffices to show that $Y\cap Z\cap R$ belongs to $\mathcal S|_R$ for all $Y,Z\in\mathcal T_0\cup\{V\}$. Claim~\ref{cl:round-intersections} gives three possibilities.
\begin{itemize}
\item If $Y\cap Z$ contains no fractional vertex, then $Y\cap Z\cap R=\emptyset$.
\item If $Y\cup Z$ contains every fractional vertex, then $Y\cap Z\cap R=R\setminus\bigl((Y\cap R)\triangle(Z\cap R)\bigr)$.
\item If $Y\cap Z\in\mathcal T_0$, then $Y\cap Z\cap R$ is a generator. If $Y\cap Z\in\mathcal T_1$, then $Y\cap Z\cap R$ is either $\emptyset$ or $R$.
\end{itemize}
In each case $Y\cap Z\cap R$ belongs to $\mathcal S|_R$, as required.

Fix $a\in R$. For each $b\in R\setminus\{a\}$, choose $Y\in\mathcal T_0$ separating $a$ and $b$. Whichever of $Y\cap R$ and $R\setminus Y$ contains $a$ belongs to $\mathcal S|_R$ and omits $b$. Intersecting $R$ with all the chosen sides gives $\{a\}\in\mathcal S|_R$. Every subset of $R$ is the symmetric difference of its singletons. Thus $\mathcal S|_R=2^R$, which gives $|\mathcal S|\ge 2^{|R|}$.

\medskip\noindent\textbf{The upper bound from the Eventown theorem.}\enspace
By Claim~\ref{cl:round-intersections}, $|Y\cap Z\cap V_{\mathrm{frac}}|$ is even for all $Y,Z\in\mathcal T_0\cup\{V\}$. Thus any two generators of $\mathcal S$ have even intersection. The identity
\[
 |(A\triangle B)\cap C|\equiv |A\cap C|+|B\cap C|\pmod 2
\]
applied in each argument gives $|A\cap B|\equiv0\pmod 2$ for all $A,B\in\mathcal S$, including $A=B$. The Eventown theorem of Berlekamp~\cite{berlekamp} and Graver~\cite{graver} bounds the size of such a family on an $n$-element set by $2^{\lfloor n/2\rfloor}$. Since $V_{\mathrm{frac}}$ is the disjoint union of $R$ and $V_{\mathrm{pair}}$, with $|R|>|V_{\mathrm{pair}}|$, the two bounds give
\[
 2^{|R|}\le|\mathcal S|\le 2^{\lfloor |V_{\mathrm{frac}}|/2\rfloor}<2^{|R|}.
\]
This contradiction proves that the required vertices $a$ and $b$ exist.
\end{proof}

Apply Claim~\ref{cl:round-two} while $|V_{\mathrm{frac}}|>2|V_{\mathrm{pair}}|$, recomputing the sets for the new vector $q$ after each step. Each step decreases $|V_{\mathrm{frac}}|$ by two. When the process stops,
\[
 |V_{\mathrm{frac}}|\le 2|V_{\mathrm{pair}}|\le 6 .
\]
If $V_{\mathrm{frac}}=\emptyset$, Lemma~\ref{le:realize-q} gives the required orientation. Otherwise $V_{\mathrm{pair}}$ is either one pair containing $r$ or the union of two such pairs. We round each remaining entry by adding $+1/2$ or $-1/2$. Claim~\ref{cl:round-signs} chooses the signs so that $q(V)=|E|$ and $\out_q(X)=k+1$ for every $X\in\mathcal T$ still hold after rounding. Claim~\ref{cl:round-remaining} checks the cuts on which the inequality was strict.

When $V_{\mathrm{pair}}=\{r,u,v\}$, the following estimate excludes tight cuts separating $r$ from both $u$ and $v$. We will also use the estimate to bound the loss when rounding the last six entries.
\begin{claim}\label{cl:round-root-cut}
Suppose $V_{\mathrm{pair}}=\{r,u,v\}$. For every $X\subseteq V\setminus\{r\}$ containing both $u$ and $v$,
\begin{equation}\label{eq:round-add-root}
 \out_q(X)-\out_q(X\cup\{r\})
 =\inn_q(X)-\inn_q(X\cup\{r\})\ge k-\tfrac12 .
\end{equation}
In particular, $X\notin\mathcal T$ and $\bar X\notin\mathcal T$.
\end{claim}
\begin{proof}[Proof of Claim~\ref{cl:round-root-cut}]
The pairs $\{r,u\}$ and $\{r,v\}$ both define cuts of size $2k+2$. By the \hyperref[obs:two-vertex-edges]{two-vertex calculation in Section~\ref*{sec:reduced-graphs}}, at least $k$ edges join $r$ to each of $u$ and $v$. Thus $i(X\cup\{r\})-i(X)\ge2k$. Since $r$ is fractional, $q(r)=d_r-q(r)=k+\tfrac12$. By the definitions of $\out_q$ and $\inn_q$, both differences in \eqref{eq:round-add-root} equal $i(X\cup\{r\})-i(X)-(k+\tfrac12)$, which is at least $2k-(k+\tfrac12)=k-\tfrac12$.

If $\bar X=\{r\}$, then $|X|=|V|-1$ and $|\bar X|=1$, so neither set belongs to $\mathcal T$ by definition. We may therefore assume that $\bar X\setminus\{r\}$ is nonempty. Both $\out_q(X\cup\{r\})$ and $\inn_q(X\cup\{r\})$ are at least $k$, by \eqref{eq:q-box} if $\bar X\setminus\{r\}$ is a singleton and by \eqref{eq:q-strict} otherwise. Hence \eqref{eq:round-add-root} gives $\out_q(X),\inn_q(X)\ge2k-\tfrac12>k+1$, which proves the assertion about $\mathcal T$.
\end{proof}

We now choose the signs of the remaining fractional entries so that each tight cut retains its value.
\begin{claim}\label{cl:round-signs}
There is an assignment of signs $\varepsilon_v\in\{-1,1\}$ to the vertices $v\in V_{\mathrm{frac}}$ such that $V_{\mathrm{frac}}$ and each $X\cap V_{\mathrm{frac}}$ with $X\in\mathcal T$ contain equally many vertices of each sign. We may also require $\varepsilon_r=1$ and $\varepsilon_v=-1$ for every $v\in V_{\mathrm{pair}}\setminus\{r\}$.
\end{claim}
\begin{proof}[Proof of Claim~\ref{cl:round-signs}]
We seek signs whose sum on $V_{\mathrm{frac}}$ is zero. Under that condition the sign sums on the two sides of any cut are negatives of each other. If one side has no fractional vertex, its sum is already zero. Otherwise the two sides of a tight cut contain positive even numbers of fractional vertices. Their total is at most six, so at least one side contains exactly two. Thus every tight cut that still imposes a condition asks for opposite signs at a particular pair of fractional vertices.

Let $M$ consist of every two-element set of the form $X\cap V_{\mathrm{frac}}$ or $\bar X\cap V_{\mathrm{frac}}$ for $X\in\mathcal T_0$. Distinct members of $M$ are disjoint. Indeed, Claim~\ref{cl:round-intersections} gives an even intersection size for any two members, and two distinct pairs share at most one vertex. For a cut represented in $\mathcal T_1$, its two-element side either has no fractional vertex or is $\{r,w\}$ with $w\in V_{\mathrm{pair}}\setminus\{r\}$.

Define the auxiliary simple graph $H$ by
\[
 V(H)=V_{\mathrm{frac}},\qquad
 E(H)=M\cup\bigl\{\{r,w\}:w\in V_{\mathrm{pair}}\setminus\{r\}\bigr\}.
\]
Thus $M$ is a matching in $H$. It suffices to give opposite signs to the ends of every edge of $H$ and to balance the total sign sum.

We first show that every component of $H$ is a path, possibly a single vertex. If $V_{\mathrm{pair}}=\{r,w\}$, then $H$ is obtained from the matching $M$ by adding $\{r,w\}$. If this edge is already in $M$, then $H$ is itself a matching. Otherwise it joins two distinct components of $M$, each a single edge or an isolated vertex, to form a path.

Now suppose $V_{\mathrm{pair}}=\{r,u,v\}$. The edges $\{r,u\}$ and $\{r,v\}$ form the path $u,r,v$ in $H$. Consider an edge of $M$ and write it as $Y\cap V_{\mathrm{frac}}$, where $Y$ is a side of a cut represented in $\mathcal T_0$. By Claim~\ref{cl:round-root-cut}, this cut puts $r$ on the same side as at least one of $u$ and $v$. If $r\in Y$, then $u$ or $v$ must be the second fractional vertex in $Y$. Hence the only possible edges of $M$ at $r$ are $\{r,u\}$ and $\{r,v\}$. If $r\notin Y$, then at least one of $u$ and $v$ lies outside $Y$, so the edge cannot be $\{u,v\}$.

It follows that $r$ has exactly two neighbors in $H$ and that $u$ and $v$ are not adjacent. Each of $u$ and $v$ has at most one neighbor outside the path $u,r,v$, since every edge from the path to another vertex belongs to the matching $M$. Any such neighbor has degree one in $H$, as all its incident edges belong to $M$. Thus the component containing $r$ consists of the path $u,r,v$ with at most one additional vertex at each end (Figure~\ref{fig:sign-path}). Every other component is a single edge or an isolated vertex.

We assign alternating signs along each path. Each even-order path contributes zero to the total sign sum. Each odd-order path can contribute either $+1$ or $-1$, according to the sign at its first vertex. Since $|V(H)|$ is even, the number of odd-order paths is even. Choose half of them to contribute $+1$ and half to contribute $-1$. The total is zero and every edge has opposite signs at its ends, so all tight cuts are balanced. Negating every sign if necessary makes $r$ positive. All other vertices of $V_{\mathrm{pair}}$ are its neighbors in $H$ and hence are negative.
\end{proof}
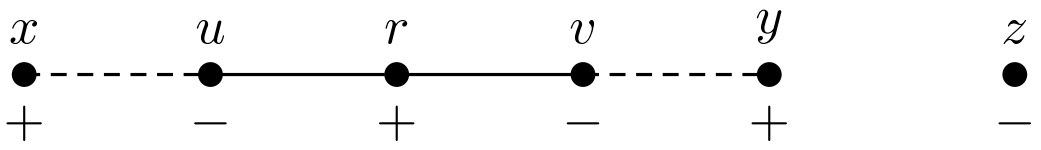
\begin{figure}[tbp]
\centering
\begin{tikzpicture}[x=1.12cm,y=1cm,font=\small]
  \draw[densely dashed,semithick] (0,0)--(1.1,0) (3.3,0)--(4.4,0);
  \draw[semithick] (1.1,0)--(3.3,0);
  \foreach \pos/\name/\sgn in {0/x/+,1.1/u/-,2.2/r/+,3.3/v/-,4.4/y/+,5.85/z/-} {
    \node[point] at (\pos,0) {};
    \node[above=2pt] at (\pos,0) {$\name$};
    \node[below=2pt] at (\pos,0) {$\sgn$};
  }
\end{tikzpicture}
\captionsetup{font=footnotesize}
\caption{The auxiliary graph $H$ when both ends of $u,r,v$ have a new neighbor. The dashed edges form $M$.}
\label{fig:sign-path}
\end{figure}

Choose the signs from Claim~\ref{cl:round-signs} and define the rounded vector $q'\in\mathbb Z^V$ by setting $q'(v)=q(v)+\varepsilon_v/2$ for $v\in V_{\mathrm{frac}}$ and $q'(v)=q(v)$ otherwise. The signs sum to zero on $V_{\mathrm{frac}}$, so $q'(V)=q(V)=|E|$. For each $X\in\mathcal T$, the signs also sum to zero on $X\cap V_{\mathrm{frac}}$. Hence $q'(X)=q(X)$ and $\out_{q'}(X)=\out_q(X)=k+1$. It remains to check the nontrivial cuts for which \eqref{eq:q-strict} is strict before rounding.
\begin{claim}\label{cl:round-remaining}
For every $X\subseteq V$ with $2\le |X|\le |V|-2$, we have $\out_{q'}(X)\ge k+1$.
\end{claim}
\begin{proof}[Proof of Claim~\ref{cl:round-remaining}]
In view of the equality just proved for $X\in\mathcal T$, we may assume that $2\le |X|\le |V|-2$ and $\out_q(X)>k+1$. Since the signs sum to zero on $V_{\mathrm{frac}}$,
\[
 \out_{q'}(X)-\out_q(X)
 =\frac12\sum_{v\in X\cap V_{\mathrm{frac}}}\varepsilon_v
 =-\frac12\sum_{v\in\bar X\cap V_{\mathrm{frac}}}\varepsilon_v .
\]
Thus the loss $\out_q(X)-\out_{q'}(X)$ is at most half the smaller of $|X\cap V_{\mathrm{frac}}|$ and $|\bar X\cap V_{\mathrm{frac}}|$. These two numbers have the same parity because $|V_{\mathrm{frac}}|$ is even. Since $q(X)$ is a sum of half-integral entries, $\out_q(X)=q(X)-i(X)$ is an integer if the smaller number is even and a nonintegral half-integer if it is odd.
\begin{itemize}
\item If the smaller number is zero, one of the two sums is empty. Hence
\[
 \out_{q'}(X)=\out_q(X)\ge k+1 .
\]
\item If the smaller number is one, $\out_q(X)$ is a nonintegral half-integer greater than $k+1$, and the loss is at most $\tfrac12$. Thus
\[
 \out_{q'}(X)\ge\out_q(X)-\tfrac12\ge(k+\tfrac32)-\tfrac12=k+1 .
\]
\item If the smaller number is two, $\out_q(X)$ is an integer greater than $k+1$, and the loss is at most one. Thus
\[
 \out_{q'}(X)\ge\out_q(X)-1\ge(k+2)-1=k+1 .
\]
\end{itemize}

Since $|V_{\mathrm{frac}}|\le6$, the only remaining case has three fractional vertices in $X$ and three in $\bar X$. Again $\out_q(X)\ge k+\tfrac32$. If any of the three signs in $X$ is positive, the loss is at most $\tfrac12$, so $\out_{q'}(X)\ge\out_q(X)-\tfrac12\ge k+1$. Suppose all three signs in $X$ are negative. Then all three signs in $\bar X$ are positive, and the loss on $X$ is $\tfrac32$. Since $6=|V_{\mathrm{frac}}|\le2|V_{\mathrm{pair}}|$ and $|V_{\mathrm{pair}}|\le3$, we have $V_{\mathrm{pair}}=\{r,u,v\}$. Claim~\ref{cl:round-signs} gives $u,v\in X$ and $r\in\bar X$.

The set $X\cup\{r\}$ contains $u$ and $v$, and its complement $\bar X\setminus\{r\}$ contains the two vertices of positive sign other than $r$ (Figure~\ref{fig:six}). Thus $X\cup\{r\}$ defines a nontrivial cut, and \eqref{eq:q-strict} gives $\out_q(X\cup\{r\})\ge k+1$ before rounding. Since $k-\tfrac12\ge\tfrac32$, the estimate \eqref{eq:round-add-root} in Claim~\ref{cl:round-root-cut} gives
\[
 \out_{q'}(X)=\out_q(X)-\tfrac32\ge\out_q(X\cup\{r\})\ge k+1 . \qedhere
\]
\end{proof}

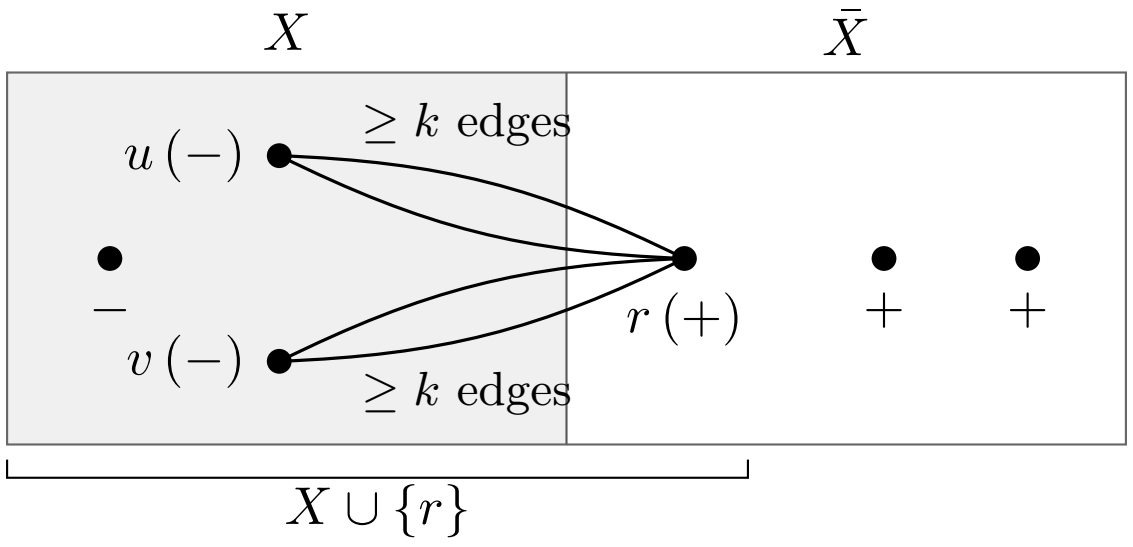
\begin{figure}[tbp]
\centering
\captionsetup{font=footnotesize}
\begin{tikzpicture}[x=1cm,y=1cm,font=\small]
  \fill[black!6] (0,-1.23) rectangle (3.7,1.23);
  \draw[draw=black!60] (0,-1.23) rectangle (7.4,1.23);
  \draw[draw=black!65] (3.7,-1.23)--(3.7,1.23);
  \node at (1.85,1.50) {$X$};
  \node at (5.55,1.50) {$\bar X$};
  \coordinate (u) at (1.80,.68);
  \coordinate (v) at (1.80,-.68);
  \coordinate (r) at (4.48,0);
  \foreach \endpoint in {u,v} {
    \draw[semithick] (\endpoint) to[bend left=12] (r);
    \draw[semithick] (\endpoint) to[bend right=12] (r);
  }
  \node[font=\footnotesize] at (3.04,.89) {$\ge k$ edges};
  \node[font=\footnotesize] at (3.04,-.89) {$\ge k$ edges};
  \node[point,label=left:{$u\,(-)$}] at (u) {};
  \node[point,label=left:{$v\,(-)$}] at (v) {};
  \node[point,label=below:{$-$}] at (.68,0) {};
  \node[point,label=below:{$r\,(+)$}] at (r) {};
  \node[point,label=below:{$+$}] at (5.8,0) {};
  \node[point,label=below:{$+$}] at (6.75,0) {};
  \draw[thin] (0,-1.33)--(0,-1.45)--(4.9,-1.45)--(4.9,-1.33);
  \node[anchor=north,inner sep=1pt] at (2.45,-1.45) {$X\cup\{r\}$};
\end{tikzpicture}
\caption{The six fractional vertices when rounding decreases $\out_q(X)$ by $\tfrac32$.}
\label{fig:six}
\end{figure}

The vector $q'$ satisfies \eqref{eq:q-box} because each changed entry was rounded from $d_v/2$ to one of its two nearest integers. Since $q'(V)=|E|$ and Claim~\ref{cl:round-remaining} gives \eqref{eq:q-strict}, Lemma~\ref{le:realize-q} shows that $q'$ is the outdegree vector of the required orientation $D^\ast$.
\end{proof}

\begin{remark}\label{rem:pair-cut}
The condition \eqref{eq:pair-cut} cannot be omitted. Replace each edge of a $(2k+1)$-cycle by $k$ parallel edges and add a vertex $r$ adjacent to every cycle vertex. All degrees are $2k+1$. For a nontrivial cut, let $X$ be the side avoiding $r$. It is a nonempty proper subset of the cycle vertices, so at least two original cycle edges cross $X$. Including the edges from $X$ to $r$ gives $d(X)\ge2k+|X|\ge2k+2$. Equality holds when $X=\{u,v\}$ consists of consecutive cycle vertices. An orientation $D$ satisfying \eqref{eq:strict} would send $k+1$ edges each way across this cut, forcing $\out_D(u)-\inn_D(u)=-(\out_D(v)-\inn_D(v))$. These differences are odd and cannot alternate in sign around an odd cycle.
\end{remark}

\section{Matching the target outdegrees}\label{sec:move}
Throughout this section, $k\ge2$ and $(G,r)$ is a reduced rooted graph. Fix a target orientation $D^\ast$ given by Proposition~\ref{pr:round}, so that \eqref{eq:box} and \eqref{eq:strict} hold. Our goal is to prove the following proposition.
\begin{proposition}\label{pr:normalize}
Let $D$ be a feasible orientation of $G$ with $\out_D(r)=\out_{D^\ast}(r)$. There is a feasible sequence of flips avoiding $r$ that leads from $D$ to an orientation $D'$ with $\out_{D'}(v)=\out_{D^\ast}(v)$ for every $v\in V$.
\end{proposition}

For a current orientation $D$, define the deviation at each vertex by
\[
 z_D(v)=\out_D(v)-\out_{D^\ast}(v)\qquad(v\in V).
\]
We write $z$ for $z_D$ when the current orientation is understood. After a flip we evaluate $z$ in the resulting orientation, always with the same target $D^\ast$. Summing over a set $X\subseteq V$ and applying \eqref{eq:degree} gives
\begin{equation}\label{eq:deviation-cut}
 z_D(X)=\out_D(X)-\out_{D^\ast}(X)
       =\inn_{D^\ast}(X)-\inn_D(X).
\end{equation}
We adjust the deviations by flipping the edges of directed paths. Section~\ref{subsec:positive-paths} treats a side of a tight cut on which the deviations are nonnegative. Lemma~\ref{le:pure} gives conditions under which feasible flips inside that side produce a directed path to a prescribed set of vertices. The path starts at a vertex of positive deviation, and every vertex on it has outdegree greater than $k$. In Section~\ref{subsec:cancel} we use this lemma to replace part of a path when a tight cut obstructs its reversal. This allows us to cancel one unit each of positive and negative deviation. Repeating this operation proves Proposition~\ref{pr:normalize}. Related cut arguments for path reversal and reachability appear in the proofs of Lemmas~4.9 and~4.12 of Ito et al.~\cite{ito}.

We first record how each step of a path reversal changes the cut sizes. Let $P$ be a directed path in an orientation $D$, and let $v$ be its last vertex. If we flip the edges of $P$ one at a time starting with the last edge, the orientation after each flip is $D^{P[x,v]}$, where $x$ is the first vertex of the suffix reversed so far. Reversing this suffix decreases the outdegree of $x$ by one and increases the outdegree of $v$ by one. All other outdegrees stay the same. Thus $z_{D^{P[x,v]}}=z_D-\ind_x+\ind_v$, where $\ind_x$ denotes the unit vector at $x$ in $\mathbb Z^V$. By \eqref{eq:degree}, for every $X\subseteq V$ we have
\[
 \out_{D^{P[x,v]}}(X)-\out_D(X)=
 \begin{cases}
 -1 & \text{if }x\in X\text{ and }v\notin X,\\
  1 & \text{if }v\in X\text{ and }x\notin X,\\
  0 & \text{otherwise}.
 \end{cases}
\]
Suppose $D$ is feasible. The only sets whose outgoing cut size can drop below $k$ are those for which it decreases from $k$ to $k-1$. Hence
\begin{equation}\label{eq:block}
 D^{P[x,v]}\text{ is infeasible}
 \quad\Longleftrightarrow\quad
 \out_D(X)=k\text{ for some }X\subseteq V\text{ with }x\in X,\ v\notin X .
\end{equation}
Consequently, flipping the edges of $P$ from last to first is feasible from $D$ if and only if every tight set in $D$ that meets $V(P)$ contains $v$.

\subsection{Paths from a vertex of positive deviation}\label{subsec:positive-paths}
We seek a directed path from a vertex of positive deviation to a vertex in a prescribed set $T\subseteq W$. Before choosing the path we may flip edges inside $W$, keeping the directions of all edges inside $T$. Section~\ref{subsec:cancel} uses the lemma for a single target vertex. In Section~\ref{sec:path}, $T$ will consist of the vertices of a path that lie in $W$, and keeping the edges inside $T$ fixed will allow us to preserve the path.
\begin{lemma}\label{le:pure}
Let $D$ be a feasible orientation of $G$, and let $\emptyset\ne T\subseteq W\subsetneq V$ satisfy $\inn_D(W)=k$. Suppose $z_D(u)\ge0$ for every $u\in W$ and $z_D(W)>0$. If $T=\{t\}$, assume also that $\inn_{D^\ast}(t)>k$ or $\inn_{D[W]}(t)>0$.

There is a feasible sequence of flips in $E(G[W])\setminus E(G[T])$ leading to an orientation $D'$ with $z_{D'}(u)\ge0$ for every $u\in W$. In $D'[W]$ there is a directed path $P$ from a vertex of positive deviation to a vertex of $T$ such that $\out_{D'}(u)>k$ for every $u\in V(P)$. If $\inn_{D^\ast}(t)>k$ for every $t\in T$, the path can be chosen to consist of a single vertex of $T$.
\end{lemma}
\begin{proof}
We prove the lemma by induction on $|W|$. Fix $D$, $W$, and $T$ as in the statement. We first find a path without imposing the outdegree condition.
\begin{claim}\label{cl:positive-path}
There is a directed path $P$ in $D[W]$ from $w$ to $t$ such that
\[
 V(P)\cap T=\{t\},\qquad z_D(w)>0,\qquad
 z_D(u)=0\quad (u\in V(P)\setminus\{w\}).
\]
\end{claim}
\begin{proof}[Proof of Claim~\ref{cl:positive-path}]
Let $X$ be the set of vertices of $W$ that can reach a vertex of $T$ in $D[W]$. It contains $T$, and no edge enters $X$ from $W\setminus X$. Hence $k\le\inn_D(X)\le\inn_D(W)=k$, so the edges entering $X$ are exactly those entering $W$ (Figure~\ref{fig:reach-t}). By \eqref{eq:deviation-cut}, $z_D(X)=\inn_{D^\ast}(X)-k$.

We have $z_D(X)>0$ if $X=W$ by hypothesis. If $X\subsetneq W$ and $|X|\ge2$, then $|\bar X|\ge2$ as well, so $\inn_{D^\ast}(X)>k$ by \eqref{eq:strict}. In the remaining case $X=T=\{t\}$. No edge of $D[W]$ enters $t$, so the singleton hypothesis gives $\inn_{D^\ast}(t)>k$. In every case, $z_D(X)=\sum_{u\in X}z_D(u)>0$, so some vertex of $X$ has positive deviation. By the definition of $X$, this vertex can reach $T$ in $D[W]$. Choose a shortest directed path in $D[W]$ from the set of vertices of positive deviation to $T$. It first meets $T$ at its last vertex. No vertex after the first has positive deviation, since the suffix from that vertex would be shorter. All deviations on $W$ are nonnegative, so the remaining vertices of the path have deviation zero.
\end{proof}

\begin{figure}[tb]
\centering
\begin{tikzpicture}[x=1cm,y=1cm,font=\small]
  \draw[black!75,rounded corners=3pt] (0,-1.18) rectangle (10.95,1.37);
  \filldraw[fill=black!5,draw=black!65,rounded corners=3pt] (.42,-.90) rectangle (9.12,1.03);
  \node[anchor=north east] at (10.88,1.34) {$W$};
  \node[anchor=north west] at (.47,.98) {$X$};
  \node at (10.02,-.06) {$W\setminus X$};
  \foreach \id/\x/\y in {w/1.24/-.30,a/2.39/-.19,b/3.58/-.38,c/4.79/-.19,d/5.97/-.38,e/7.19/-.19,t/8.36/-.30}
    \node[point] (\id) at (\x,\y) {};
  \node[below=2pt] at (w) {$w$};
  \node[below=2pt] at (t) {$t$};
  \node[point] (offleft) at (2.97,.55) {};
  \node[point] (offright) at (6.59,.55) {};
  \foreach \id/\x in {offleft/2.97,c/4.79,offright/6.59} {
    \node[point] (from\id) at (\x,1.83) {};
    \draw[path arrow] (from\id)--(\id);
  }
  \node at (5.67,1.80) {$\cdots$};
  \draw[path arrow] (offleft)--(b);
  \draw[path arrow] (offright)--(e);
  \foreach \a/\b in {w/a,a/b,b/c,c/d,d/e,e/t}
    \draw[path arrow,very thick] (\a)--(\b);
  \node at (4.79,-.66) {$P$};
\end{tikzpicture}
\captionsetup{font=footnotesize}
\caption{In $D$, the edges entering $X$ are exactly those entering $W$.}
\label{fig:reach-t}
\end{figure}
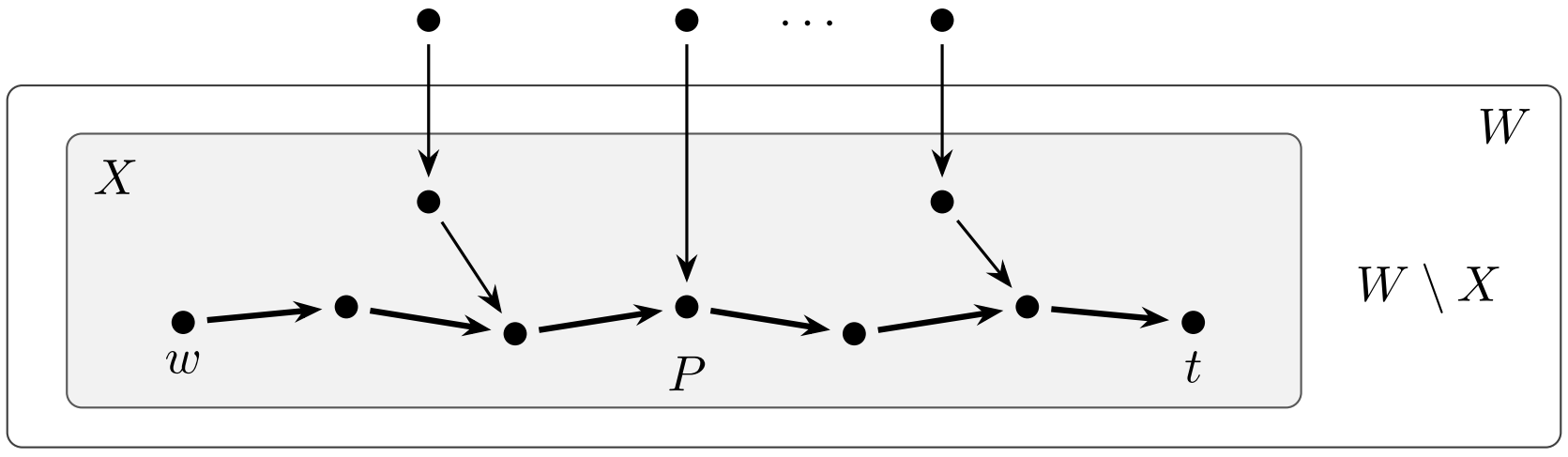

Consider all pairs $(D_0,P)$ such that $D_0$ is reachable from $D$ by feasible flips in $E(G[W])\setminus E(G[T])$, $z_{D_0}(u)\ge0$ for every $u\in W$, and $P$ satisfies the conditions of Claim~\ref{cl:positive-path} in $D_0[W]$. At least one such pair exists. Indeed, $D_0=D$ is reachable by the empty flip sequence, its deviations on $W$ are nonnegative by hypothesis, and Claim~\ref{cl:positive-path} supplies a path in $D[W]$. Choose $D_0$ and $P$ to minimize
\[
 \bigl|\{u\in V(P):\out_{D_0}(u)=k\}\bigr|.
\]
Let $w$ and $t$ be the first and last vertices of $P$. Since $z_{D_0}(w)>0$, we have $\out_{D_0}(w)>k$.

If $w=t$, the orientation $D'=D_0$ and the one-vertex path at $t$ satisfy the conclusion of Lemma~\ref{le:pure}, since $z_{D_0}(t)>0$ and $\out_{D_0}(t)>k$. Assume henceforth that $w\ne t$. We distinguish two cases according to the outdegrees on $P$ in $D_0$.
\begin{itemize}
\item Suppose that $P$ contains a vertex of outdegree $k$. Let $v$ be the first such vertex, so that $\inn_{D_0}(v)=d_v-k\ge k+1$ by \eqref{eq:min-degree}.
\item Suppose that $\out_{D_0}(u)>k$ for every $u\in V(P)$. If $\inn_{D^\ast}(u)=k$ for some $u\in T$, then $D'=D_0$ and $P$ give the required orientation and path, since the lemma permits a path of positive length. The remaining subcase is $\inn_{D^\ast}(u)>k$ for every $u\in T$, since $D^\ast$ is feasible. In this subcase let $v=t$, so that $\inn_{D^\ast}(v)>k$.
\end{itemize}
For either choice of $v$, we have $v\ne w$, since $\out_{D_0}(w)>k$ and $t\ne w$. The condition on $P$ in Claim~\ref{cl:positive-path} then gives $z_{D_0}(v)=0$, so $\inn_{D_0}(v)=\inn_{D^\ast}(v)$ by \eqref{eq:deviation-cut}. In the first case we proved $\inn_{D_0}(v)>k$, and in the second we proved $\inn_{D^\ast}(v)>k$. Thus in either case $\inn_{D_0}(v)=\inn_{D^\ast}(v)>k$.

Suppose $D_0^{P[x,v]}$ is feasible for every $x\in V(P[w,v])$. Flipping the edges of $P[w,v]$ from last to first is then feasible. Since $P$ lies in $D_0[W]$ and $V(P)\cap T=\{t\}$, every edge flipped belongs to $E(G[W])\setminus E(G[T])$. After the last flip, the deviation at $w$ has decreased by one and that at $v$ has increased by one. Thus the deviations on $W$ are again nonnegative. If $v=t$, the resulting orientation and the one-vertex path at $t$ prove the lemma. Otherwise $P[v,t]$ is still directed, starts at a vertex of deviation one, and has one fewer vertex of outdegree $k$ than $P$ had in $D_0$ (Figure~\ref{fig:transfer-v}). This contradicts our choice of $D_0$ and $P$.

\begin{figure}[tbp]
\centering
\begin{tikzpicture}[x=1cm,y=1cm,font=\small]
  \foreach \row/\y in {before/1.43,after/-.12}{
    \foreach \id/\x in {w/0,a/1.37,b/2.74,v/4.11,c/5.48,t/6.85}
      \node[point] (\id\row) at (\x,\y) {};
    \foreach \id in {w,v,t}
      \node[above=2pt] at (\id\row) {$\id$};
    \foreach \a/\b in {v/c,c/t}
      \draw[ordinary edge] (\a\row)--(\b\row);
  }
  \node[anchor=east] at (-.55,1.43) {Before};
  \node[anchor=east] at (-.55,-.12) {After};
  \foreach \a/\b/\i in {w/a/3,a/b/2,b/v/1}{
    \draw[ordinary edge] (\a before)--node[above=1pt,font=\scriptsize,text=black] {$\i$} (\b before);
    \draw[flipped edge] (\b after)--(\a after);
  }
  \node[below=5pt,font=\footnotesize] at (wbefore) {$z_{D_0}(w)$};
  \node[below=3pt,font=\footnotesize] at (wafter) {$z_{D_0}(w)-1$};
  \node[below=5pt,font=\footnotesize] at (vbefore) {$z=0,\ d^+=k$};
  \node[below=3pt,font=\footnotesize] at (vafter) {$z=1,\ d^+=k+1$};
\end{tikzpicture}
\captionsetup{font=footnotesize}
\caption{Reversing $P[w,v]$, shown with three edges numbered in flip order.}
\label{fig:transfer-v}
\end{figure}
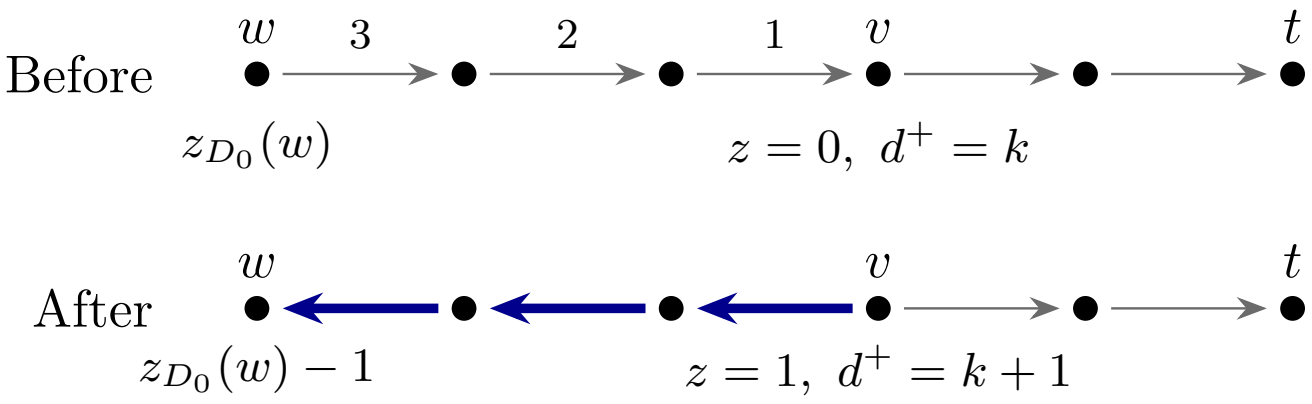

It remains to consider the case in which a suffix reversal is infeasible. The next claim gives a smaller set to which we can apply induction.
\begin{claim}\label{cl:positive-obstruction}
Let $x\in V(P[w,v])$ be a vertex for which $D_0^{P[x,v]}$ is infeasible. Then there is a set $W'\subsetneq W$ with $v\in W'$, $x\notin W'$, $\inn_{D_0}(W')=k$, and $z_{D_0}(W')>0$.
\end{claim}
\begin{proof}[Proof of Claim~\ref{cl:positive-obstruction}]
Flips inside $W$ preserve $\inn_{D_0}(W)=k$. By Lemma~\ref{le:local} there is a set $X$ with $\out_{D_0^{P[x,v]}}(X)<k$ such that $X$ or $\bar X$ is a proper subset of $W$. Reversing $P[x,v]$ can decrease $\out_{D_0}(X)$ only by one and only when $x\in X$ and $v\notin X$. Thus $\out_{D_0}(X)=k$. Both sides have at least two vertices. Indeed, $x$ precedes $v$, so $\out_{D_0}(x)>k$, and we also have $\inn_{D_0}(v)>k$. By \eqref{eq:strict} and \eqref{eq:deviation-cut}, $z_{D_0}(X)=k-\out_{D^\ast}(X)<0$. Since the deviations on $W$ are nonnegative, $X$ cannot be contained in $W$. Thus $W'=\bar X$ is a proper subset of $W$ with $\inn_{D_0}(W')=k$ and $z_{D_0}(W')=-z_{D_0}(X)>0$.
\end{proof}

Take $W'$ as in Claim~\ref{cl:positive-obstruction}. If $|T\cap W'|\ge2$, apply induction inside $W'$ with target set $T\cap W'$. The resulting flips avoid every edge inside $T$, and the deviations on $W\setminus W'$ do not change. The path given by induction ends in $T\cap W'$ and proves the lemma, including the one-vertex conclusion when every vertex of $T$ has target indegree greater than $k$.

We may therefore assume $|T\cap W'|\le1$. Consider the vertices $u\in W'\cap V(P[v,t])$ for which $\inn_{D^\ast}(u)>k$ or the edge of $P$ entering $u$ lies in $G[W']$. This set is nonempty because $v\in W'$ and $\inn_{D^\ast}(v)>k$. Let $p$ be its last vertex in the order on $P$.

By the choice of $p$, we have $\inn_{D^\ast}(p)>k$ or $\inn_{D_0[W']}(p)>0$. We may therefore apply induction inside $W'$ with target $\{p\}$. The resulting flips avoid $E(G[T])$ because $|T\cap W'|\le1$. We obtain an orientation $D_1$ with nonnegative deviations on $W$ and a directed path $Q$ in $D_1[W']$ from a vertex of positive deviation to $p$, all of whose vertices have outdegree greater than $k$ in $D_1$. When $\inn_{D^\ast}(p)>k$, the induction hypothesis allows us to choose $Q$ to consist of $p$ alone.

\begin{figure}[tbp]
\centering
\begin{tikzpicture}[x=1cm,y=1cm,font=\small]
  \draw[black!75,rounded corners=3pt] (-.60,-1.51) rectangle (13.35,1.86);
  \node[anchor=south east] at (13.26,-1.44) {$W$};
  \filldraw[fill=black!6,draw=black!65,rounded corners=3pt] (-.23,-1.18) rectangle (10.52,.65);
  \node[anchor=north west] at (-.17,.61) {$W'$};
  \node[point,label=above:$w$] (w) at (.32,1.18) {};
  \node[point,label=above:$v$] (v) at (1.48,.07) {};
  \node[point] (midold) at (2.53,.25) {};
  \node[point,label=above:$p$] (p) at (3.62,.06) {};
  \node[point] (outsideone) at (5.03,1.25) {};
  \node[point] (hitone) at (6.45,.06) {};
  \node[point] (outsidetwo) at (7.91,1.25) {};
  \node[point] (hittwo) at (9.36,.06) {};
  \node[point] (outsidethree) at (10.87,1.25) {};
  \node[point,label=above:$t$] (t) at (12.48,1.25) {};
  \foreach \a/\b in {w/v,v/midold,midold/p}
    \draw[path arrow,draw=black!55] (\a)--(\b);
  \foreach \a/\b in {p/outsideone,outsideone/hitone,hitone/outsidetwo,outsidetwo/hittwo,hittwo/outsidethree,outsidethree/t}
    \draw[path arrow,very thick] (\a)--(\b);
  \node[point,label={[font=\footnotesize]left:$z_{D_1}>0$}] (src) at (1.72,-.64) {};
  \node[point] (midnew) at (3.45,-.68) {};
  \draw[path arrow,dashed] (src)--node[below,font=\footnotesize] {$Q$} (midnew);
  \draw[path arrow,dashed] (midnew)--(hitone);
  \node[point] (returnmid) at (5.13,.22) {};
  \draw[path arrow,dashed] (hitone)--(returnmid);
  \draw[path arrow,dashed] (returnmid)--(p);
  \foreach \a/\i in {hitone/1,hittwo/2}{
    \node[below=1pt,inner sep=1pt,font=\footnotesize] (name\i) at (\a.south) {$u_{\i}$};
    \draw[black!55,thin] (name\i.south)--++(0,-.13)
      node[below,inner sep=2pt,font=\footnotesize,text=black] {$\inn_{D^\ast}(u_{\i})=k$};
  }
\end{tikzpicture}
\captionsetup{font=footnotesize}
\caption{After $p$, the bold suffix $P[p,t]$ meets $W'$ at $u_1$ and $u_2$. The dashed path $Q$ meets the suffix at $u_1$, so a path in their union can avoid $p$.}
\label{fig:splice}
\end{figure}
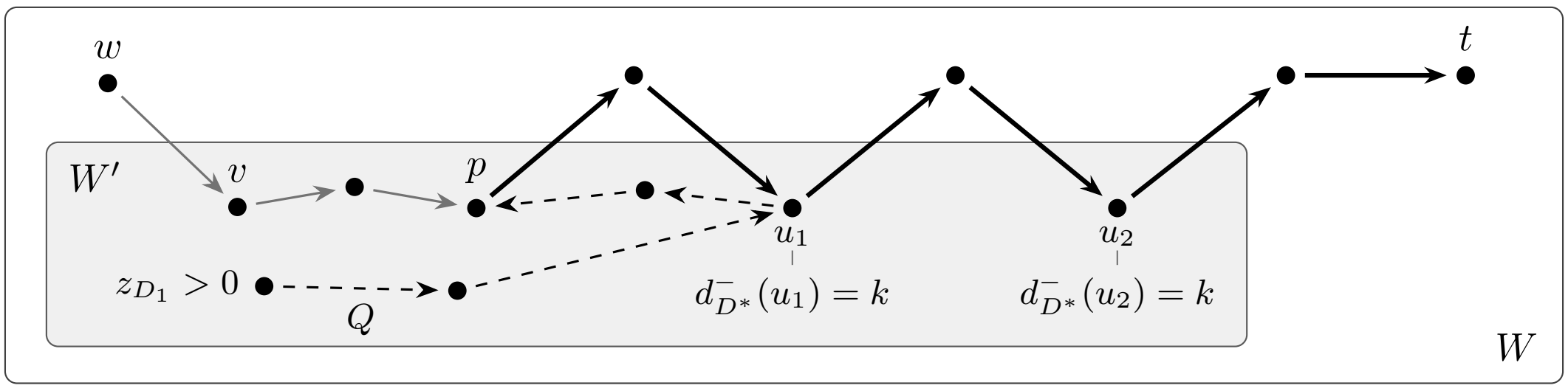

If $p=t$, then $Q$ ends at $t\in T$, so $D'=D_1$ and $Q$ give the orientation and path required by Lemma~\ref{le:pure}. In particular, if $\inn_{D^\ast}(u)>k$ for every $u\in T$, our choice of $Q$ gives the one-vertex path at $t$. Suppose instead that $p\ne t$. By the choice of $p$, no edge of $P[p,t]$ lies in $G[W']$, so $Q$ followed by $P[p,t]$ is a directed walk in $D_1[W]$ (Figure~\ref{fig:splice}).

Let $P'$ be a shortest directed path in $Q\cup P[p,t]$ from a vertex of positive deviation in $D_1$ to $T$. By minimality, $P'$ meets $T$ only at its last vertex and has zero deviation after its first vertex. Every vertex of $P'$ with outdegree $k$ in $D_1$ lies strictly after $p$ on $P$ and outside $W'$. Indeed, all vertices of $Q$ have outdegree greater than $k$, and for $u\in W'$ strictly after $p$ the choice of $p$ gives
\[
 \out_{D_1}(u)=d_u-\inn_{D^\ast}(u)+z_{D_1}(u)\ge d_u-k>k .
\]
Outside $W'$ the outdegrees in $D_1$ and $D_0$ agree. Thus every vertex of $P'$ with outdegree $k$ in $D_1$ occurs strictly after $p$ on $P$ and has outdegree $k$ in $D_0$. The vertex $v$ occurs at or before $p$ on $P$, hence strictly before $t$. Since $v\ne t$, the choice of $v$ gives $\out_{D_0}(v)=k$. It follows that
\[
 \bigl|\{u\in V(P'):\out_{D_1}(u)=k\}\bigr|
 <
 \bigl|\{u\in V(P):\out_{D_0}(u)=k\}\bigr|.
\]
This contradicts the choice of $D_0$ and $P$.
\end{proof}

\subsection{Canceling deviations of opposite signs}\label{subsec:cancel}
We now consider a side $W$ of a tight cut that contains deviations of both signs. Transferring one unit of outdegree from a vertex of positive deviation to a vertex of negative deviation decreases $\sum_{u\in W}|z_D(u)|$ by two. The next lemma shows that this decrease can be achieved by feasible flips inside $W$.
\begin{lemma}\label{le:mixed}
Let $D$ be a feasible orientation of $G$, and let $\emptyset\ne W\subsetneq V$ define a tight cut in $D$. If $z_D$ takes both positive and negative values on $W$, then a feasible sequence of flips inside $W$ leads from $D$ to an orientation $D'$ such that
\[
 \sum_{u\in W}|z_{D'}(u)|=\sum_{u\in W}|z_D(u)|-2.
\]
\end{lemma}
\begin{proof}
We use induction on $|W|$. Reversing all edges of both $D$ and $D^\ast$ preserves feasibility, changes the sign of each deviation, and commutes with flips. Since $\delta_G(W)$ is tight, we may therefore assume that $\inn_D(W)=k$. We first find a path whose endpoints have the two signs we wish to cancel.

\begin{claim}\label{cl:mixed-path}
There is a directed path $P$ from $w$ to $t$ in $D[W]$ such that
\[
 z_D(w)>0,\qquad z_D(t)<0,\qquad
 z_D(u)=0\quad (u\in V(P)\setminus\{w,t\}).
\]
\end{claim}
\begin{proof}[Proof of Claim~\ref{cl:mixed-path}]
Let $X$ be the set of vertices of $W$ from which a vertex of negative deviation is reachable in $D[W]$. Every negative vertex of $W$ belongs to $X$, and no edge of $D[W]$ enters $X$ from $W\setminus X$. Since $\emptyset\ne X\subseteq W\subsetneq V$, feasibility of $D$ and $D^\ast$ and \eqref{eq:deviation-cut} give
\[
 k\le\inn_D(X)\le\inn_D(W)=k,\qquad
 z_D(X)=\inn_{D^\ast}(X)-k\ge0.
\]
Thus $X$ contains a positive vertex as well. By the definition of $X$, there is a directed path in $D[X]$ from a positive vertex to a negative one. Take a shortest such path. An internal vertex of positive or negative deviation would give a shorter suffix or prefix, respectively.
\end{proof}

Fix any path $P$ as in Claim~\ref{cl:mixed-path}. Write $n_k(D,P)$ for the number of internal vertices of $P$ with outdegree $k$ in $D$. For fixed $|W|$ we use induction on $\bigl(n_k(D,P),|E(P)|\bigr)$ in lexicographic order. Thus we may finish by reaching an orientation $D_1$ with the same total absolute deviation on $W$ and a path as in Claim~\ref{cl:mixed-path} with a smaller pair. Flips inside $W$ preserve the directions across $\delta_G(W)$, so $W$ still defines a tight cut in $D_1$.

Let $v$ be the first internal vertex of $P$ with $\out_D(v)=k$, or let $v=t$ if there is none. Every vertex preceding $v$ on $P$ has outdegree greater than $k$ in $D$, including $w$ since $z_D(w)>0$. We also have $\inn_D(v)>k$. Indeed, if $v\ne t$, then $\inn_D(v)=d_v-k\ge k+1$, and if $v=t$, then $\inn_D(t)=\inn_{D^\ast}(t)-z_D(t)>k$. We distinguish two cases according to whether the edges of $P[w,v]$ can be flipped from last to first.

\medskip\noindent{\large\bfseries Case 1. Every suffix reversal is feasible}\par\nopagebreak\smallskip\noindent
Suppose that $D^{P[x,v]}$ is feasible for every suffix $P[x,v]$ of $P[w,v]$. Flipping the edges of $P[w,v]$ from last to first gives a feasible sequence ending at $D_1=D^{P[w,v]}$, with
\[
 z_{D_1}=z_D-\ind_w+\ind_v.
\]
If $v=t$, then $z_D(w)\ge1$ and $z_D(t)\le-1$, so the total absolute deviation on $W$ decreases by exactly two. Take $D'=D_1$.

Suppose $v\ne t$. Since $z_D(v)=0$, the transfer from $w$ to $v$ preserves the total absolute deviation on $W$. The suffix $P[v,t]$ is directed in $D_1[W]$, and its deviations meet the conditions in Claim~\ref{cl:mixed-path}, since
\[
 z_{D_1}(v)=1,\qquad z_{D_1}(t)=z_D(t)<0,\qquad
 z_{D_1}(u)=0\quad (u\in V(P[v,t])\setminus\{v,t\}).
\]
The vertex $v$ was the first internal vertex of outdegree $k$ on $P$, and the outdegrees strictly after $v$ are unchanged. Thus
\[
 n_k(D_1,P[v,t])=n_k(D,P)-1.
\]
Induction in $D_1$ gives the required further flips inside $W$. This completes Case~1.

\medskip\noindent{\large\bfseries Case 2. Some suffix reversal is infeasible}\par\nopagebreak\smallskip\noindent
Fix a suffix $P[x,v]$ for which $D^{P[x,v]}$ is infeasible. We work in $D$, before making any flips. We first locate a tight cut separating $x$ and $v$ with one side strictly inside $W$ (Figure~\ref{fig:mixed-cut}).
\begin{claim}\label{cl:mixed-cut}
Some nonempty proper subset $W'$ of $W$ satisfies one of the following two alternatives.
\begin{align*}
 &v\in W',\quad x\notin W',\quad \inn_D(W')=k,\quad z_D(W')>0,\\
 &x\in W',\quad v\notin W',\quad \out_D(W')=k,\quad z_D(W')<0.
\end{align*}
\end{claim}
\begin{proof}[Proof of Claim~\ref{cl:mixed-cut}]
By Lemma~\ref{le:local}, there is a set $X$ with $\out_{D^{P[x,v]}}(X)<k$ such that $X$ or $\bar X$ is a nonempty proper subset of $W$. The cut formula preceding \eqref{eq:block} gives
\[
 \out_D(X)=k,\qquad x\in X,\qquad v\in\bar X.
\]
The infeasible suffix has positive length, so $x$ precedes $v$ and $\out_D(x)>k$. Also $\inn_D(v)>k$. Hence $X\ne\{x\}$ and $\bar X\ne\{v\}$, so the cut is nontrivial. Equations \eqref{eq:strict} and \eqref{eq:deviation-cut} give
\[
 z_D(X)=k-\out_{D^\ast}(X)\le-1,\qquad z_D(\bar X)=-z_D(X)\ge1.
\]
If $\bar X\subsetneq W$, take $W'=\bar X$ to obtain the first alternative. Otherwise $X\subsetneq W$, and $W'=X$ gives the second.
\end{proof}

\begin{figure}[tbp]
\centering
\begin{tikzpicture}[x=1cm,y=1cm,font=\small]
  \foreach \offset/\first/\second in {0/.73/-.27,6.83/-.27/.73}{
    \begin{scope}[shift={(\offset,0)}]
      \draw[rounded corners=3pt,black!70] (0,-1.07) rectangle (6.29,1.37);
      \node at (3.15,1.08) {$W$};
      \filldraw[rounded corners=3pt,fill=black!6,draw=black!60] (.17,-.86) rectangle (6.12,.23);
      \node at (3.15,-.64) {$W'$};
      \node[point,label=left:$x$] (cx) at (.61,\first) {};
      \node[point] (a) at (1.68,\second) {};
      \node[point] (b) at (2.55,\second) {};
      \node[point] (c) at (3.68,\first) {};
      \node[point] (d) at (4.55,\first) {};
      \node[point,label=right:$v$] (cv) at (5.63,\second) {};
      \foreach \f/\g in {cx/a,a/b,b/c,c/d,d/cv} \draw[path arrow,thick] (\f)--(\g);
    \end{scope}
  }
  \node[font=\footnotesize] at (3.15,-1.42) {Case 2a. $W'=\bar X$, \ $\inn_D(W')=k$};
  \node[font=\footnotesize] at (9.98,-1.42) {Case 2b. $W'=X$, \ $\out_D(W')=k$};
\end{tikzpicture}
\captionsetup{font=footnotesize}
\caption{In $D$, the endpoints of $P[x,v]$ lie on opposite sides of the cut of $W'$.}
\label{fig:mixed-cut}
\end{figure}

Choose $W'$ as in Claim~\ref{cl:mixed-cut}. If $z_D$ takes both signs on $W'$, apply induction to $W'$, since $|W'|<|W|$. The total absolute deviation then decreases by two on $W'$ and hence on $W$, as every deviation outside $W'$ is unchanged.

It remains to consider the cases in which all deviations on $W'$ are nonnegative or all are nonpositive. Suppose first that they are nonnegative. If flips inside $W'$ give an orientation $D_1$ with $z_{D_1}(u)\ge0$ for all $u\in W'$, then
\[
 \sum_{u\in W'}|z_{D_1}(u)|=z_{D_1}(W')=z_D(W')=\sum_{u\in W'}|z_D(u)|.
\]
The middle equality holds because all flips are internal to $W'$. If the deviations on $W'$ are nonpositive in both orientations, the same calculation applies to $-z_{D_1}$ and $-z_D$. In both cases every deviation outside $W'$ is unchanged. It therefore suffices to obtain such a $D_1$ and a directed path $P'$ in $D_1[W]$ satisfying the sign conditions of Claim~\ref{cl:mixed-path} with a smaller pair $\bigl(n_k(D_1,P'),|E(P')|\bigr)$.

\smallskip\noindent\textbf{Case 2a. $\inn_D(W')=k$.}\par\nopagebreak\noindent
We have $v\in W'$ and $x\notin W'$ (Figure~\ref{fig:mixed-cut}, left). Since $z_D(W')>0$, all deviations on $W'$ are nonnegative. In particular, $t\notin W'$ because $z_D(t)<0$. Thus $v\ne t$, and the choice of $v$ gives $\out_D(v)=k$, $z_D(v)=0$, and $\inn_{D^\ast}(v)=\inn_D(v)>k$.

Let $p$ be the last vertex of $P$ in $W'$. We apply Lemma~\ref{le:pure} to $W'$ with target set $\{p\}$. To check the hypothesis at $p$, observe that $p$ occurs at or after $v$. If $p=v$, then $\inn_{D^\ast}(p)>k$. If $p$ occurs after $v$, the path $P[x,v]$ enters $W'$ at a vertex other than $p$. Thus at most $k-1$ of the $k$ edges entering $W'$ in $D$ enter $p$. Since $\inn_D(p)\ge k$, we have $\inn_{D[W']}(p)\ge1$.

The lemma gives feasible flips inside $W'$ leading to an orientation $D_1$ with nonnegative deviations on $W'$ and a directed path $Q$ in $D_1[W']$ from a vertex of positive deviation to $p$. Every vertex of $Q$ has outdegree greater than $k$ in $D_1$. Start at the last vertex of $Q$ with positive deviation, follow $Q$ to $p$, and then follow $P[p,t]$ to $t$. By the choice of $p$, every vertex of $P[p,t]$ after $p$ lies outside $W'$. Hence the suffix retains its directions and meets $Q$ only at $p$. The resulting path $P'$ lies in $D_1[W]$. Its internal vertices have deviation zero, and $z_{D_1}(t)=z_D(t)<0$.

Every internal vertex counted by $n_k(D_1,P')$ lies strictly between $p$ and $t$ on $P$, where the outdegrees are unchanged. The original path $P$ also has the internal vertex $v$ of outdegree $k$ at or before $p$. Thus $n_k(D_1,P')\le n_k(D,P)-1$.

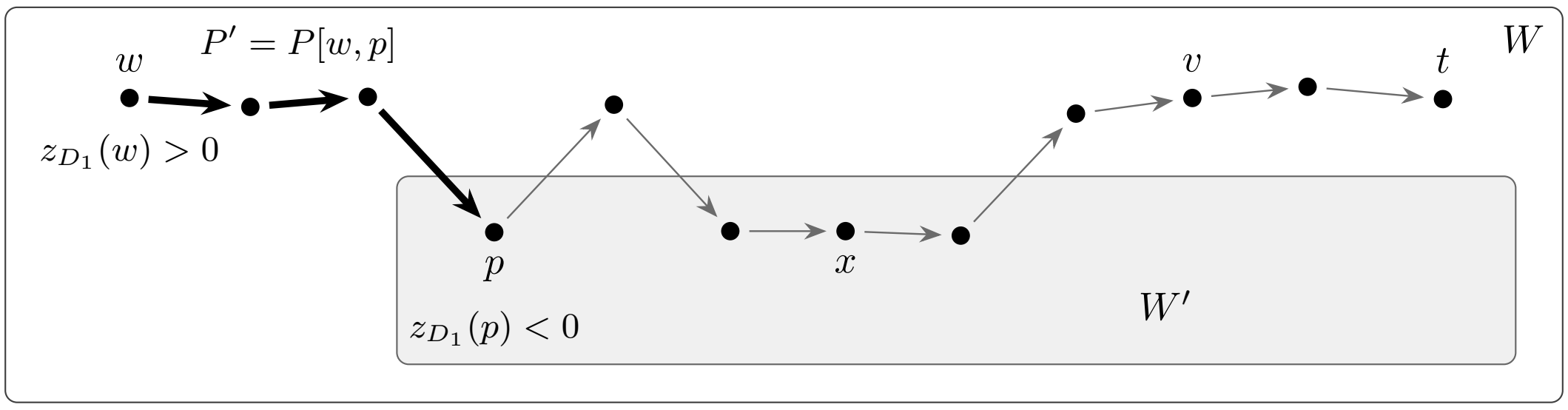
\begin{figure}[tbp]
\centering
\begin{tikzpicture}[x=1cm,y=1cm,font=\small]
  \draw[black!75,rounded corners=3pt] (-.63,-1.81) rectangle (13.29,1.72);
  \node[anchor=north east,inner sep=3pt] at (13.24,1.67) {$W$};
  \filldraw[fill=black!6,draw=black!60,rounded corners=3pt]
    (2.87,-1.47) rectangle (12.87,.21);
  \node at (9.74,-.94) {$W'$};
  \foreach \id/\x/\y in {w/.48/.91,wa/1.56/.83,wb/2.61/.92,p/3.74/-.29,
      pa/4.81/.85,pb/5.85/-.28,x/6.88/-.28,
      xa/7.91/-.32,xb/8.94/.77,v/9.98/.91,
      va/11.01/1.01,t/12.22/.90}
    \node[point] (\id) at (\x,\y) {};
  \foreach \id in {w,v,t}
    \node[above=3pt,inner sep=1pt] at (\id.north) {$\id$};
  \foreach \id in {p,x}
    \node[below=2.5pt,inner sep=1pt] at (\id.south) {$\id$};
  \foreach \a/\b in {w/wa,wa/wb,wb/p}
    \draw[path arrow,draw=black,line width=1.8pt,-{Stealth[length=2.65mm,width=2.05mm]}] (\a)--(\b);
  \node[above=2pt,font=\footnotesize] at (1.99,1.02) {$P'=P[w,p]$};
  \foreach \a/\b in {p/pa,pa/pb,pb/x,x/xa,xa/xb,xb/v,v/va,va/t}
    \draw[ordinary edge] (\a)--(\b);
  \node[below=5pt,inner sep=1.5pt,font=\footnotesize] at (w.south) {$z_{D_1}(w)>0$};
  \node[font=\footnotesize] at (3.74,-1.15) {$z_{D_1}(p)<0$};
\end{tikzpicture}
\captionsetup{font=footnotesize}
\caption{In Case 2b, the bold prefix $P[w,p]$ ends at the first vertex of $P$ in $W'$.}
\label{fig:first-entry}
\end{figure}

\smallskip\noindent\textbf{Case 2b. $\out_D(W')=k$.}\par\nopagebreak\noindent
We have $x\in W'$ and $v\notin W'$ (Figure~\ref{fig:mixed-cut}, right). Let $p$ be the first vertex of $P$ in $W'$ when $P$ is traversed from $w$ to $t$ (Figure~\ref{fig:first-entry}). All deviations on $W'$ are nonpositive, so $z_D(w)>0$ implies $w\notin W'$. Hence $p$ occurs after $w$ and at or before $x$. In particular, $p$ is internal to $P$ and precedes $v$. By Claim~\ref{cl:mixed-path} and the choice of $v$,
\[
 z_D(p)=0,\qquad \out_{D^\ast}(p)=\out_D(p)>k.
\]
We apply the direction-reversed form of Lemma~\ref{le:pure} to $W'$ with target set $\{p\}$. Its cut and deviation hypotheses hold since $\out_D(W')=k$, $z_D(u)\le0$ for every $u\in W'$, and $z_D(W')<0$. Since $\out_{D^\ast}(p)>k$, the path from $p$ to a vertex of negative deviation in the conclusion of the lemma can be chosen to consist of $p$ alone. We thus obtain a feasible sequence of flips inside $W'$ from $D$ to an orientation $D_1$ such that
\[
 z_{D_1}(p)<0,\qquad z_{D_1}(u)\le0\quad(u\in W').
\]

Take $P'=P[w,p]$. Since $p$ is its only vertex in $W'$, none of its edges was flipped and its vertices other than $p$ retain their deviations and outdegrees. Thus $P'$ is a directed path in $D_1[W]$ from $w$ to $p$ with $z_{D_1}(w)>0$, $z_{D_1}(p)<0$, and deviation zero at each internal vertex. All its internal vertices precede $v$ on $P$ and have outdegree greater than $k$ in $D_1$. Since $p$ precedes $t$,
\[
 n_k(D_1,P')=0\le n_k(D,P),\qquad |E(P')|<|E(P)|.
\]

In both subcases induction on the smaller pair gives the required decrease by two starting from $D_1$. Prepending the feasible flips from $D$ to $D_1$, which preserve the total absolute deviation on $W$ between these two orientations, completes Case~2.
\end{proof}

Applying Lemma~\ref{le:mixed} repeatedly inside $V\setminus\{r\}$ gives Proposition~\ref{pr:normalize}.

\begin{proof}[Proof of Proposition~\ref{pr:normalize}]
Put $W=V\setminus\{r\}$. Since $d_r=2k+1$ and $D$ is feasible, either $\out_D(r)=k$ or $\inn_D(r)=k$, so $\delta_G(W)$ is tight. Also $z_D(W)=0$, since both outdegree vectors have total $|E|$ and agree at $r$. As long as some deviation on $W$ is nonzero, there is a deviation of each sign on $W$. Lemma~\ref{le:mixed} then decreases the sum of the absolute deviations on $W$ by two using only edges internal to $W$. These flips preserve both the tight cut and the sum of the deviations on $W$. Repeating the argument makes every deviation zero while keeping the direction of every edge at $r$ fixed.
\end{proof}

\section{Path and cycle reversals}\label{sec:cycle}
Proposition~\ref{pr:normalize} allows us to match the outdegrees of two orientations that agree at $r$. Once their outdegrees agree, the edges on which they differ decompose into directed cycles. We show how to reverse one such cycle by single-edge flips, first treating a path that occurs as a segment of the cycle. We then use these reversals to prove both properties of Proposition~\ref{pr:rooted}.

\subsection{Reversing a prescribed path}\label{sec:path}
In this subsection and the next, $k\ge2$, $(G,r)$ is a reduced rooted graph, and $D^\ast$ is the target orientation of Proposition~\ref{pr:round}.

Suppose that $D$ is an orientation with $z_D=\ind_w-\ind_x$ for some $w,x\in V$. We use the following feasibility criterion throughout this section.
\begin{equation}\label{eq:unit-test}
 D\text{ is feasible}\quad\Longleftrightarrow\quad
 \inn_D(w)\ge k\quad\text{and}\quad\out_D(x)\ge k .
\end{equation}
Indeed, on every nontrivial cut, \eqref{eq:strict} and \eqref{eq:deviation-cut} give $\out_D(X)=\out_{D^\ast}(X)+z_D(X)\ge(k+1)-1=k$. If $w\ne x$, then $\inn_D(w)=\inn_{D^\ast}(w)-1$ and $\out_D(x)=\out_{D^\ast}(x)-1$. Every other indegree and outdegree is at least its value in $D^\ast$. Thus the two bounds in \eqref{eq:unit-test} are equivalent to $\inn_{D^\ast}(w)>k$ and $\out_{D^\ast}(x)>k$, respectively. If $w=x$, then $z_D=0$ and every directed cut has the same size as in $D^\ast$, so feasibility is automatic.

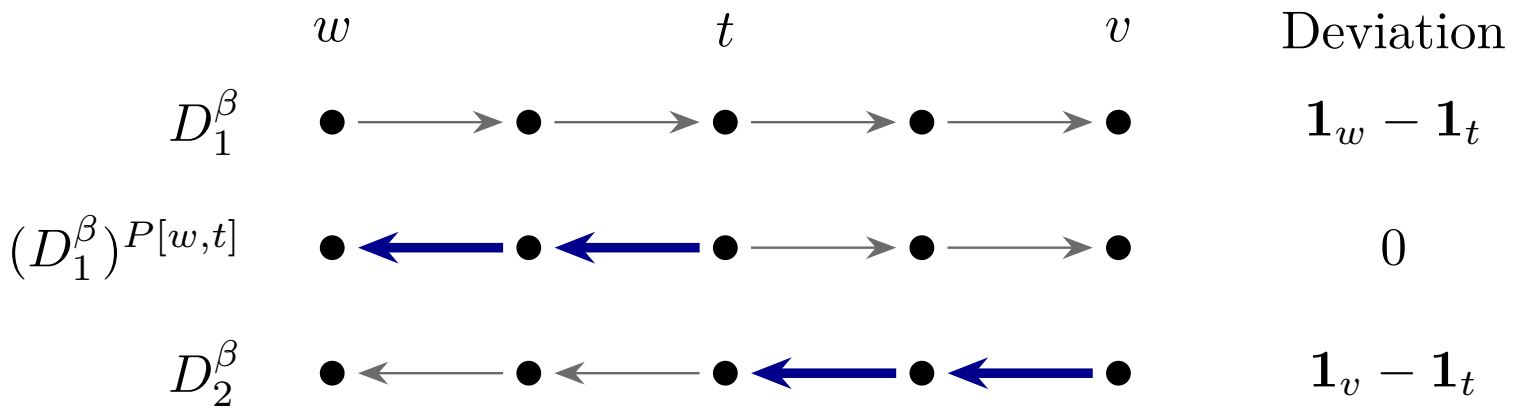
\begin{figure}[tbp]
\centering
\begin{tikzpicture}[x=1cm,y=1cm,font=\small]
  \foreach \id/\xx in {w/0,t/2.60,v/5.20} \node at (\xx,1.61) {$\id$};
  \node at (7.02,1.61) {Deviation};
  \foreach \row/\yy/\name/\dev in {1/1/{$D_1^\beta$}/{\ind_w-\ind_t},2/.17/{$(D_1^\beta)^{P[w,t]}$}/{0},3/-.66/{$D_2^\beta$}/{\ind_v-\ind_t}}{
    \node[anchor=east] at (-.46,\yy) {\name};
    \foreach \id/\xx in {w/0,l/1.30,t/2.60,r/3.90,v/5.20}
      \node[point] (\id\row) at (\xx,\yy) {};
    \node at (7.02,\yy) {$\dev$};
    \ifnum\row=1
      \foreach \a/\b in {w/l,l/t,t/r,r/v} \draw[ordinary edge] (\a\row)--(\b\row);
    \else\ifnum\row=2
      \foreach \a/\b in {t/l,l/w} \draw[flipped edge] (\a\row)--(\b\row);
      \foreach \a/\b in {t/r,r/v} \draw[ordinary edge] (\a\row)--(\b\row);
    \else
      \foreach \a/\b in {t/l,l/w} \draw[ordinary edge] (\a\row)--(\b\row);
      \foreach \a/\b in {v/r,r/t} \draw[flipped edge] (\a\row)--(\b\row);
    \fi\fi
  }
\end{tikzpicture}
\captionsetup{font=footnotesize}
\caption{The two successive path reversals, with the deviation after each reversal.}
\label{fig:meeting}
\end{figure}

To reverse a directed cycle one segment at a time, we need each completed sequence to change precisely the edges of its segment. As in Section~\ref{subsec:cancel}, we consider deviations of opposite signs. Here the positive deviation is initially at $w$ and the negative deviation at $x$. The segment to be reversed is a path from $w$ to $v$ avoiding $x$.
\begin{lemma}\label{le:exact}
Let $D_1$ be a feasible orientation with $z_{D_1}=\ind_w-\ind_x$, where $w\ne x$. Let $P$ be a directed path of positive length in $D_1$ from $w$ to $v$ avoiding $x$. Suppose that $\inn_{D^\ast}(v)>k$ and that $\inn_{D^\ast}(u)=k$ for every internal vertex $u$ of $P$. Then there is a feasible sequence $\alpha$ from $D_1$ to $D_1^P$. If $r\notin V(P)$, we may choose $\alpha$ so that $\alpha|_{B_r}$ reduces to the empty sequence.
\end{lemma}
\begin{proof}
Put $D_2=D_1^P$. Since $P$ avoids $x$, we have $\out_{D_2}(x)=\out_{D_1}(x)\ge k$. Together with $z_{D_2}=\ind_v-\ind_x$ and $\inn_{D_2}(v)=\inn_{D^\ast}(v)-1\ge k$, this gives feasibility of $D_2$ by \eqref{eq:unit-test}. If every suffix reversal $D_1^{P[y,v]}$ is feasible, flip $P$ from last to first. Otherwise choose an internal vertex $y$ for which the suffix reversal is infeasible. By \eqref{eq:block} there is a set $W$ with $y\in W$, $v\notin W$, and $\out_{D_1}(W)=k$ (Figure~\ref{fig:exact-cut}). We have
\[
 \out_{D_1}(y)=d_y-k>k=\out_{D_1}(W),\qquad
 \inn_{D_1}(v)=\inn_{D^\ast}(v)>k=\inn_{D_1}(\bar W).
\]
Hence $W\ne\{y\}$ and $\bar W\ne\{v\}$, so both sides of the cut have at least two vertices. By \eqref{eq:strict} and \eqref{eq:deviation-cut},
\[
 -1\le(\ind_w-\ind_x)(W)=z_{D_1}(W)=k-\out_{D^\ast}(W)\le-1 .
\]
Thus $x\in W$, $w,v\notin W$, and $\out_{D_2}(W)=\out_{D_1}(W)=k$.

\begin{figure}[tbp]
\centering
\begin{tikzpicture}[x=1cm,y=1cm,font=\small]
 \filldraw[fill=black!6,draw=black!65,rounded corners=3pt] (1.68,-1.27) rectangle (6.95,.06);
 \node at (6.60,-.94) {$W$};
 \foreach \id/\xx/\yy in {w/.05/.67,l/1.06/.57,a/2.12/-.35,y/3.18/-.38,b/4.24/-.35,i/5.15/.69,j/6.19/-.35,h/7.56/.59,v/8.86/.68}
   \node[point] (\id) at (\xx,\yy) {};
 \foreach \id in {a,y,b,j}
   \draw[line width=.55pt] (\id.center) circle[radius=3.4pt];
 \foreach \id in {w,v} \node[above=3pt] at (\id) {$\id$};
 \node[below=4pt] at (y) {$y$};
 \foreach \f/\g in {w/l,l/a,a/y} \draw[ordinary edge] (\f)--(\g);
 \foreach \f/\g in {y/b,b/i,i/j,j/h,h/v}
   \draw[path arrow,draw=black,line width=1.65pt,-{Stealth[length=2.5mm,width=1.95mm]}] (\f)--(\g);
 \draw[black!75,line width=.55pt] (3.18,1.20)--(3.18,1.36)
   --node[above=1pt,text=black] {$P[y,v]$} (8.86,1.36)--(8.86,1.20);
 \node[point,label=right:$x$] at (4.88,-.87) {};
\end{tikzpicture}
\captionsetup{font=footnotesize}
\caption{The circled vertices form $T=W\cap V(P)$. Reversing $P[y,v]$ lowers $\out_{D_1}(W)$ by one.}
\label{fig:exact-cut}
\end{figure}
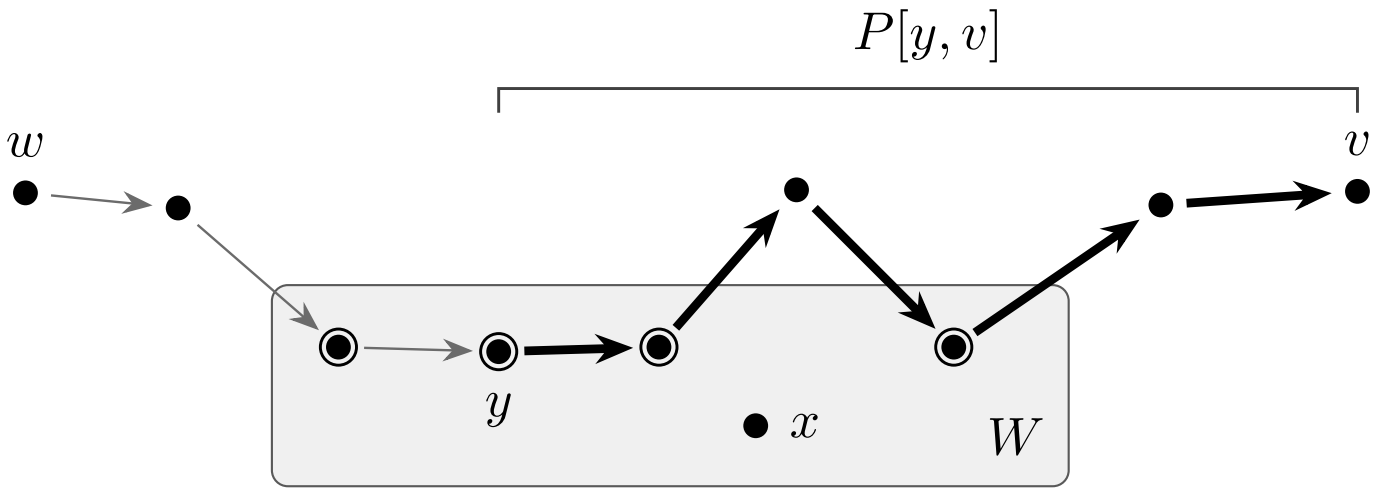

We move the negative deviation to $P$ while keeping every edge of $P$ fixed. Take $T=W\cap V(P)$, which contains $y$. Each $u\in T$ is internal to $P$, so $\out_{D^\ast}(u)=d_u-k>k$. Apply the direction-reversed form of Lemma~\ref{le:pure} to $D_1$ with sets $W$ and $T$. The deviations on $W$ are nonpositive and sum to $-1$. The one-vertex conclusion gives feasible flips $\beta$ in $E(G[W])\setminus E(G[T])$ and a vertex $t\in T$ with $z_{D_1^\beta}=\ind_w-\ind_t$. Every edge of $P$ inside $W$ has both ends in $T$, so $\beta$ avoids $E(P)$.

The same sequence $\beta$ is feasible from $D_2$. Indeed, $D_1$ and $D_2$ agree off $P$ and have the same outdegree at each vertex of $W$. These outdegrees still agree after any prefix of $\beta$, since the same edges are flipped in the same directions. By \eqref{eq:degree}, the two resulting orientations therefore have the same incoming and outgoing cut sizes on each subset of $W$. Since $\out_{D_2}(W)=k$, Lemma~\ref{le:local} gives feasibility from $D_2$ at every step.

Starting from $D_1^\beta$, flip $P[w,t]$ from last to first, and then flip $P[t,v]$ from last to first (Figure~\ref{fig:meeting}). The first reversal gives deviation zero, and the second gives $\ind_v-\ind_t$. During these reversals each nonzero deviation vector is $\ind_w-\ind_u$ or $\ind_v-\ind_u$ for an internal vertex $u$ of $P$. Here $\out_{D^\ast}(u)=d_u-k>k$. Moreover, $\inn_{D^\ast}(w)=\inn_{D_1}(w)+1>k$ and $\inn_{D^\ast}(v)>k$ by hypothesis. Thus every flip is feasible by \eqref{eq:unit-test}. We have now reached $D_2^\beta$, since precisely the edges of $P$ have been reversed since $D_1^\beta$. Applying $\beta^{\rm rev}$ to $D_2^\beta$ gives $D_2$. If $r\notin V(P)$, the restriction of the full sequence to $B_r$ consists of $\beta|_{B_r}$ followed by its reverse and hence reduces to the empty sequence.
\end{proof}

\subsection{Reversing a directed cycle}\label{sec:cycle-lemma}
The next lemma finds a directed path avoiding $r$ from a prescribed set to a vertex of indegree greater than $k$. We use it here to reverse a directed cycle and in Section~\ref{sec:root-proof} to prepare the flip of a prescribed edge at $r$.

\begin{lemma}\label{le:avoid-root}
Let $D$ be a feasible orientation and let $\emptyset\ne S\subseteq V\setminus\{r\}$ satisfy $|S|>\inn_D(r)-k$. There is a directed path $P$ in $D-r$ from $s\in S$ to $t\in V\setminus\{r\}$ such that
\[
 V(P)\cap S=\{s\},\qquad \inn_D(t)>k,\qquad
 \inn_D(u)=k\quad (u\in V(P)\setminus\{t\}).
\]
If $z_D=0$, flipping the edges of $P$ from last to first is feasible and gives $z_{D^P}=\ind_t-\ind_s$. If $t\in S$, then $s=t$ and $P$ has length zero.
\end{lemma}
\begin{proof}
Let $X$ be the set of vertices reachable in $D-r$ from a vertex of $S$. Then $S\subseteq X$, and every edge of $D$ leaving $X$ enters $r$. If $\inn_D(u)=k$ for every $u\in X$, then $\out_D(u)\ge k+1$ by \eqref{eq:min-degree}. Since $X$ is nonempty and excludes $r$, we get
\[
 \inn_D(r)\ \ge\ \out_D(X)
 =\inn_D(X)+\sum_{u\in X}\bigl(\out_D(u)-\inn_D(u)\bigr)
 \ \ge\ k+|X|\ \ge\ k+|S|,
\]
a contradiction. Thus $X$ contains a vertex of indegree greater than $k$. Take a shortest directed path $P$ in $D-r$ from $S$ to a vertex of indegree greater than $k$, and let $s$ and $t$ be its first and last vertices. A later vertex of $S$ would give a shorter suffix, and an earlier vertex of indegree greater than $k$ would give a shorter prefix. This proves the assertions about $P$.

Suppose $z_D=0$. If $s=t$, no flips are needed. Otherwise, flipping $P$ from last to first gives the orientations $D^{P[u,t]}$ for $u\in V(P)\setminus\{t\}$, ending with $u=s$. Reversing $P[u,t]$ gives $z_{D^{P[u,t]}}=\ind_t-\ind_u$. Since $\inn_D(t)>k$ and $\inn_D(u)=k$, we have
\[
 \inn_{D^{P[u,t]}}(t)=\inn_D(t)-1\ge k,\qquad
 \out_{D^{P[u,t]}}(u)=d_u-k-1\ge k,
\]
where the last inequality follows from \eqref{eq:min-degree}. Thus every intermediate orientation and $D^P$ are feasible by \eqref{eq:unit-test}.
\end{proof}

\begin{figure}[tbp]
\centering
\begin{tikzpicture}[x=1cm,y=1cm,font=\small]
  \foreach \stage/\dx in {1/0,2/4.94,3/9.88}{
    \begin{scope}[shift={(\dx,0)}]
      \foreach \id/\xx/\yy in {s/0/0,vone/-.45/-.65,vtwo/-1.23/-.65,
        vthree/-1.69/0,vfour/-1.23/.65,vfive/-.45/.65,
        a/.67/.15,b/1.32/-.05,c/1.97/.15,t/2.62/0}
        \node[point] (\id) at (\xx,\yy) {};
      \foreach \tail/\head in {vone/s,vtwo/vone,vthree/vtwo,vfour/vthree,vfive/vfour,s/vfive}{
        \ifcase\stage\relax
        \or \draw[ordinary edge] (\tail)--(\head);
        \or \draw[flipped edge]  (\head)--(\tail);
        \or \draw[ordinary edge] (\head)--(\tail);
        \fi
      }
      \foreach \tail/\head in {s/a,a/b,b/c,c/t}{
        \ifcase\stage\relax
        \or \draw[flipped edge]  (\head)--(\tail);
        \or \draw[ordinary edge] (\head)--(\tail);
        \or \draw[flipped edge]  (\tail)--(\head);
        \fi
      }
      \node[above=3pt] at (s) {$s$};
      \node[above=2pt] at (t) {$t$};
      \ifnum\stage=1
        \node[below=2pt] at (vone) {$v_1$};
        \node[below=2pt] at (vtwo) {$v_2$};
      \fi
      \ifnum\stage<3
        \node[below right=1pt,font=\footnotesize] at (s) {$-1$};
        \node[below=2pt,font=\footnotesize] at (t) {$+1$};
      \fi
      \ifcase\stage\relax
      \or \node at (.47,1.13) {$D^P$};
      \or \node at (.47,1.13) {$(D^P)^C$};
      \or \node at (.47,1.13) {$D^C$};
      \fi
    \end{scope}
  }
\end{tikzpicture}
\captionsetup{font=footnotesize}
\caption{Steps~1--3 on a six-edge cycle $C$ and a four-edge path $P$. The signs give the nonzero deviations.}
\label{fig:blocked-cycle}
\end{figure}
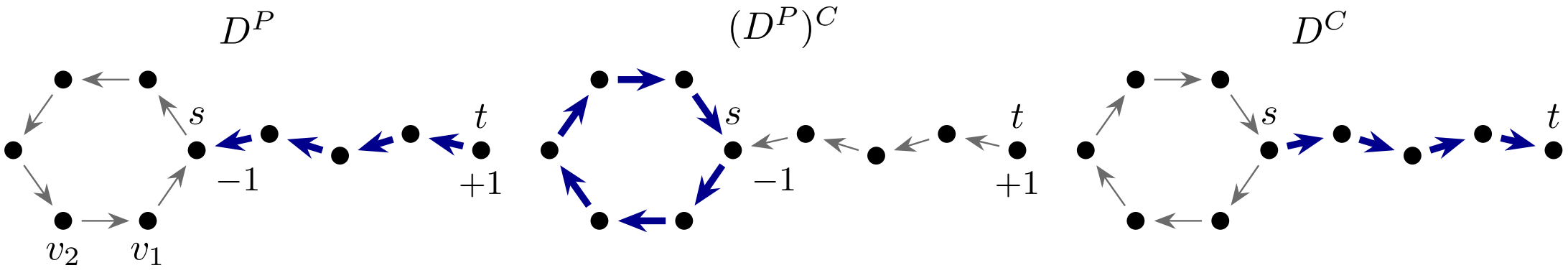

A directed cycle reversal preserves all outdegrees. The next lemma realizes such a reversal by single-edge flips when the initial outdegrees are those of $D^\ast$. It also controls the flips at $r$ when the cycle avoids $r$.
\begin{lemma}\label{le:cycle}
Let $D$ be an orientation of $G$ with the same outdegree as $D^\ast$ at every vertex and let $C$ be a directed cycle in $D$. There is a feasible sequence $\alpha$ from $D$ to $D^C$. If $r\notin V(C)$, we may choose $\alpha$ so that $\alpha|_{B_r}$ reduces to the empty sequence.
\end{lemma}
\begin{proof}
Since $z_D=0$, flipping an edge $x\to w$ of $C$ gives deviation $\ind_w-\ind_x$. By \eqref{eq:unit-test} this flip is feasible precisely when
\[
 \out_D(x)>k\quad\text{and}\quad\inn_D(w)>k.
\]

\medskip\noindent{\large\bfseries Case 1. Some edge of $C$ admits a feasible flip}\par\nopagebreak\smallskip\noindent
Choose such an edge $e=x\to w$ and flip it. Let $P=C-e$, the directed path from $w$ to $x$ in $D$. Write $w=b_0,b_1,\ldots,b_m=x$ in their order on $P$, where
\[
 \{b_1,\ldots,b_{m-1}\}
 =\{u\in V(P)\setminus\{w,x\}:\inn_{D^\ast}(u)>k\}.
\]
For $1\le i\le m$, let $P_i=P[b_{i-1},b_i]$. Let $D_i$ be the orientation after the flip of $e$ and the first $i$ path reversals (Figure~\ref{fig:cycle-first-flip}). Thus
\[
 D_0=D^e,\qquad D_i=(D_{i-1})^{P_i}\quad(1\le i\le m),\qquad D_m=D^C.
\]
The path $P_i$ is still directed from $b_{i-1}$ to $b_i$ in $D_{i-1}$ because it shares no edge with $e,P_1,\ldots,P_{i-1}$. Thus $z_{D_0}=\ind_w-\ind_x$ and
\[
 z_{D_i}=z_{D_{i-1}}-\ind_{b_{i-1}}+\ind_{b_i}
        =\ind_{b_i}-\ind_x\qquad(1\le i\le m).
\]

For $1\le i<m$, the choice of $b_1,\ldots,b_{m-1}$ gives
\[
 x\notin V(P_i),\qquad \inn_{D^\ast}(b_i)>k,\qquad
 \inn_{D^\ast}(u)=k\quad(u\in V(P_i)\setminus\{b_{i-1},b_i\}).
\]
Since $D_0$ is feasible and $z_{D_{i-1}}=\ind_{b_{i-1}}-\ind_x$, successive applications of Lemma~\ref{le:exact} give a feasible sequence $\alpha_i$ from $D_{i-1}$ to $D_i$ for each $1\le i<m$.

For the last path $P_m=P[b_{m-1},x]$, let $\alpha_m$ flip its edges from last to first. After reversing the suffix $P[u,x]$, the deviation is
\[
 z_{D_{m-1}^{P[u,x]}}
 = z_{D_{m-1}}-\ind_u+\ind_x
 = \ind_{b_{m-1}}-\ind_u .
\]
We have $\inn_{D^\ast}(b_{m-1})>k$, also when $m=1$, since then $b_{m-1}=w$ and the flip of $e$ was feasible. For each internal vertex $u$ of $P_m$, we have $\out_{D^\ast}(u)=d_u-k>k$. Thus \eqref{eq:unit-test} gives feasibility after each proper, nonempty suffix reversal. When $u=b_{m-1}$ the deviation is zero and the orientation is $D_m=D^C$.

The full sequence is $\alpha=e\alpha_1\cdots\alpha_m$. If $r\notin V(C)$, the flip of $e$ and all flips of $\alpha_m$ avoid $r$, so
\[
 \alpha|_{B_r}=(\alpha_1|_{B_r})\cdots(\alpha_{m-1}|_{B_r}).
\]
By Lemma~\ref{le:exact}, each $\alpha_i$ with $i<m$ can be chosen so that its restriction reduces to the empty sequence. Hence the same holds for $\alpha$.

\begin{figure}[tbp]
\centering
\begin{tikzpicture}[x=1cm,y=1cm,font=\small]
  \foreach \stage/\dx in {0/0,1/3.52,2/7.04,3/10.56}{
    \begin{scope}[shift={(\dx,0)}]
      \foreach \id/\xx/\yy in {w/-.62/.78,x/.62/.78,a/-1.12/.10,bone/-.86/-.58,b/0/-.87,btwo/.86/-.58,c/1.12/.10}
        \node[point] (\id) at (\xx,\yy) {};
      \node[above=2pt] at (w) {$w$};
      \node[above=2pt] at (x) {$x$};
      \node[below left=1pt] at (bone) {$b_1$};
      \node[below right=1pt] at (btwo) {$b_2$};
      \ifnum\stage=0
        \draw[flipped edge] (w)--(x);
      \else
        \draw[ordinary edge] (w)--(x);
      \fi
      \foreach \src/\dst/\segment in {w/a/1,a/bone/1,bone/b/2,b/btwo/2,btwo/c/3,c/x/3}{
        \ifnum\stage<\segment
          \draw[ordinary edge] (\src)--(\dst);
        \else\ifnum\stage=\segment
          \draw[flipped edge] (\dst)--(\src);
        \else
          \draw[ordinary edge] (\dst)--(\src);
        \fi\fi
      }
      \node at (0,1.58) {$D_{\stage}$};
      \ifcase\stage\relax
        \node at (0,-1.38) {$z=\ind_w-\ind_x$};
      \or \node at (0,-1.38) {$z=\ind_{b_1}-\ind_x$};
      \or \node at (0,-1.38) {$z=\ind_{b_2}-\ind_x$};
      \or \node at (0,-1.38) {$z=0$};
      \fi
    \end{scope}
  }
\end{tikzpicture}
\captionsetup{font=footnotesize}
\caption{Case~1 with $m=3$. Bold edges mark the flip of $e$ and the successive reversals of $P_1$, $P_2$, and $P_3$.}
\label{fig:cycle-first-flip}
\end{figure}
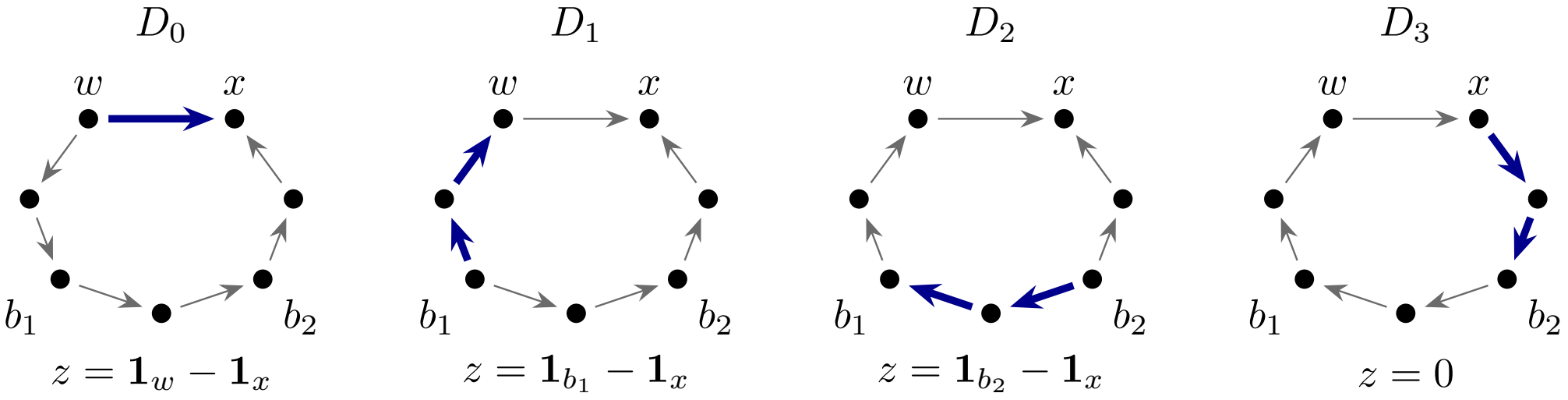

\medskip\noindent{\large\bfseries Case 2. No edge of $C$ admits a feasible flip}\par\nopagebreak\smallskip\noindent
For every edge $u\to v$ of $C$, the assumption gives
\[
 \out_D(u)>k\quad\Longrightarrow\quad
 \inn_D(v)=k\quad\Longrightarrow\quad \out_D(v)>k.
\]
If some vertex of $C$ has outdegree greater than $k$, iterating this implication around $C$ shows that every vertex of $C$ has indegree $k$. Otherwise every vertex of $C$ has outdegree $k$. Reversing all directions in $D$ and $D^\ast$ exchanges the two cases and commutes with every flip. We may therefore assume that $\inn_D(u)=k$ for every $u\in V(C)$.

Apply Lemma~\ref{le:avoid-root} with $S=V(C)\setminus\{r\}$. If $r\notin V(C)$, then $|S|\ge2$ and $\inn_D(r)\le k+1$. If $r\in V(C)$, then $|S|\ge1$ and $\inn_D(r)=k$. In either case $|S|>\inn_D(r)-k$. The resulting path $P$ goes from a vertex $s$ of $C$ to a vertex $t$ of indegree greater than $k$. Since all vertices of $C$ have indegree $k$ and $P$ avoids $r$, we have $t\notin V(C)$ and $V(P)\cap V(C)=\{s\}$.

Perform the following three sequences (Figure~\ref{fig:blocked-cycle}).
\begin{enumerate}
\item Flip $P$ from last to first. Lemma~\ref{le:avoid-root} gives feasibility and $z_{D^P}=\ind_t-\ind_s$.
\item Write $v_0=s,v_1,\ldots,v_\ell=s$ for the vertices encountered in one traversal of $C$ against its direction in $D$. For $1\le i\le\ell$, let $e_i$ be the edge of $C$ directed from $v_i$ to $v_{i-1}$ in $D$. Starting at $D_0=D^P$, flip $e_1,\ldots,e_\ell$ in this order, and put $D_i=(D_{i-1})^{e_i}$. The edge $e_i$ has the same direction in $D_{i-1}$ and $D$ since $e_i\notin E(P)\cup\{e_1,\ldots,e_{i-1}\}$. Thus
\[
 z_{D_0}=\ind_t-\ind_s,\qquad
 z_{D_i}=z_{D_{i-1}}-\ind_{v_i}+\ind_{v_{i-1}}
        =\ind_t-\ind_{v_i}\quad(1\le i\le\ell).
\]
Since $t\notin V(C)$ and $\inn_D(v_i)=k$, the two bounds in \eqref{eq:unit-test} are
\[
 \inn_{D_i}(t)=\inn_D(t)-1\ge k,\qquad
 \out_{D_i}(v_i)=d_{v_i}-k-1\ge k.
\]
Hence each $D_i$ is feasible. At $i=\ell$ we have $D_\ell=(D^P)^C$ and $z_{D_\ell}=\ind_t-\ind_s$.

\item Flip the edges of $P$ in their original order from $s$ to $t$. At the start, $(D^P)^C=(D^C)^P$. After the edges of $P[s,u]$ have been flipped back, the orientation is $(D^C)^{P[u,t]}$. Reversing $C$ preserves every outdegree and the direction of every edge of $P$. Hence
\[
 z_{(D^C)^{P[u,t]}}=\ind_t-\ind_u=z_{D^{P[u,t]}}
 \qquad (u\in V(P)).
\]
By \eqref{eq:degree}, $(D^C)^{P[u,t]}$ has the same directed cut sizes as $D^{P[u,t]}$, which is feasible by Step~1. At $u=t$ the suffix is empty and the orientation is $D^C$.
\end{enumerate}
If $r\notin V(C)$, both $C$ and $P$ avoid $r$, so the restriction to $B_r$ is empty. This completes Case~2.
\end{proof}

\subsection{Proof of Proposition~\ref*{pr:rooted}}\label{sec:root-proof}
We now prove Proposition~\ref{pr:rooted} for every $(2k+1)$-edge-connected graph $G$ with a root $r$ of degree $2k+1$. The reductions of Section~\ref{sec:red} allow us to argue by induction, and Lemmas~\ref{le:avoid-root} and~\ref{le:cycle} give the two properties in the remaining case.

\begin{proof}
We use induction on $|V|$. If $G$ has a nontrivial cut of size $2k+1$, apply the induction hypothesis in both contractions and use Lemma~\ref{le:glue}. If two vertices distinct from $r$ are joined by at least $k$ edges, apply the induction hypothesis after identifying them and use Lemma~\ref{le:bundle}. In each application the contracted graph has fewer vertices, and each vertex used as a root has degree $2k+1$. When neither reduction applies, $(G,r)$ is a reduced rooted graph by Section~\ref{sec:reduced-graphs}. The argument below also covers $|V|=2$.

For both properties, fix a target orientation $D^\ast$ given by Proposition~\ref{pr:round} with $\out_{D^\ast}(r)=k+1$. Such a choice is possible because \eqref{eq:box} gives $\{\out_{D^\ast}(r),\inn_{D^\ast}(r)\}=\{k,k+1\}$, and reversing all edges preserves \eqref{eq:box} and \eqref{eq:strict}.

\medskip\noindent\textbf{Property~\textup{(\ref{prop:prepare})}.}\enspace
Let $D$ be a feasible orientation and $e$ the specified edge at $r$. By reversing all edges of $D$ if necessary, assume that $e$ is directed from $r$ to $v$ and $\out_D(r)=k+1$. Proposition~\ref{pr:normalize} gives feasible flips avoiding $r$ from $D$ to an orientation $D_0$ with $z_{D_0}=0$. In $D_0$, the edge $e$ is still directed from $r$ to $v$ and $\inn_{D_0}(r)=k$.

Apply Lemma~\ref{le:avoid-root} to $D_0$ with $S=\{v\}$, for which $|S|=1>\inn_{D_0}(r)-k=0$. It gives a path $P$ in $D_0-r$ from $v$ to $t$ with $\inn_{D_0}(t)>k$. Reversing $P$ from last to first is feasible and prepares the flip of $e$ as follows (Figure~\ref{fig:prepare-root}):
\[
 z_{D_0}=0,\qquad z_{D_0^P}=\ind_t-\ind_v,\qquad
 z_{(D_0^P)^e}=\ind_t-\ind_r.
\]
Indeed, flipping $e$ adds $\ind_v-\ind_r$. In $(D_0^P)^e$, the outdegree at $r$ is $k$, the indegree at $t$ is $\inn_{D_0}(t)-1\ge k$, and every other vertex has its target outdegree. Thus \eqref{eq:unit-test} gives feasibility. All flips preceding $e$ avoid $r$. If $\inn_{D_0}(v)>k$, we may take $t=v$ and $P$ to have length zero.

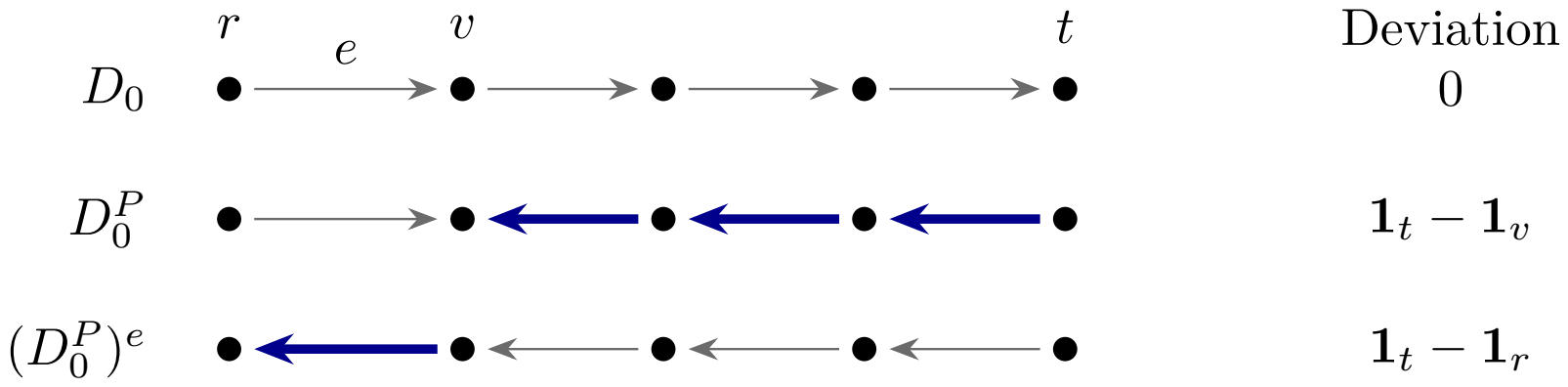
\begin{figure}[tbp]
\centering
\begin{tikzpicture}[x=1cm,y=1cm,font=\small]
 \foreach \id/\xx in {r/0,v/1.58,t/5.66} \node at (\xx,1.42) {$\id$};
 \node at (8.27,1.42) {Deviation};
 \foreach \row/\yy/\ori/\dev in {1/1/{$D_0$}/{0},2/.12/{$D_0^P$}/{\ind_t-\ind_v},3/-.76/{$(D_0^P)^e$}/{\ind_t-\ind_r}}{
   \node[anchor=east] at (-.42,\yy) {\ori};
   \foreach \id/\xx in {r/0,v/1.58,u/2.94,j/4.30,t/5.66}
     \node[point] (\id\row) at (\xx,\yy) {};
   \ifcase\row\relax
   \or
     \draw[ordinary edge] (r\row)--node[above=1pt,text=black] {$e$} (v\row);
     \foreach \a/\b in {v/u,u/j,j/t} \draw[ordinary edge] (\a\row)--(\b\row);
   \or
     \draw[ordinary edge] (r\row)--(v\row);
     \foreach \a/\b in {t/j,j/u,u/v} \draw[flipped edge] (\a\row)--(\b\row);
   \or
     \draw[flipped edge] (v\row)--(r\row);
     \foreach \a/\b in {t/j,j/u,u/v} \draw[ordinary edge] (\a\row)--(\b\row);
   \fi
   \node at (8.27,\yy) {$\dev$};
 }
\end{tikzpicture}
\captionsetup{font=footnotesize}
\caption{Bold arrows mark the reversal of $P$ in the second row and the flip at $r$ in the third.}
\label{fig:prepare-root}
\end{figure}

\medskip\noindent\textbf{Property~\textup{(\ref{prop:connect})}.}\enspace
Let $D$ and $D'$ be feasible orientations that agree on $B_r$. Since $d_r=2k+1$, we may reverse all edges in both orientations, if necessary, to assume that
\[
 \out_D(r)=\out_{D'}(r)=k+1=\out_{D^\ast}(r).
\]
This is valid because reversing all edges preserves feasibility and commutes with each flip. By Proposition~\ref{pr:normalize} there are feasible sequences $\alpha$ from $D$ to $D_0$ and $\alpha'$ from $D'$ to $D'_0$, both avoiding $r$, with $z_{D_0}=z_{D'_0}=0$. In particular, $D_0$ and $D'_0$ still agree on $B_r$.

Let $H$ consist of the edges on which $D_0$ and $D'_0$ differ, directed as in $D_0$. For each vertex $u$, reversing all these edges changes its outdegree by $\inn_H(u)-\out_H(u)=\out_{D'_0}(u)-\out_{D_0}(u)=0$. Hence $E(H)$ decomposes into edge-disjoint directed cycles, each avoiding $r$. Apply Lemma~\ref{le:cycle} to them successively. Each completed reversal preserves the outdegrees and the directions of the edges on the remaining cycles, so the lemma applies again. Let $\gamma$ be the concatenation of these sequences, possibly empty. Then
\[
 D\xrightarrow{\alpha} D_0\xrightarrow{\gamma} D'_0
   \xrightarrow{(\alpha')^{\rm rev}}D'.
\]
Since $\alpha$ and $\alpha'$ use no edge of $B_r$, the restriction of the full sequence to $B_r$ is
\[
 \bigl(\alpha\gamma(\alpha')^{\rm rev}\bigr)|_{B_r}=\gamma|_{B_r}.
\]
The right-hand side reduces to the empty sequence by Lemma~\ref{le:cycle} applied to each cycle. This proves property~\textup{(\ref{prop:connect})}.
\end{proof}

\section{Proof of Theorem~\ref*{th:main}}\label{sec:finish}
We complete the proof of Theorem~\ref{th:main}. For sufficiency, assume that $\lambda(G)\ge 2k+1$. When $k=1$, the result follows from the theorem of Greene and Zaslavsky~\cite{gz}, also proved by Fukuda, Prodon, and Sakuma~\cite{fps}. For $k\ge 2$, we apply the rooted proposition by adding a vertex of degree $2k+1$.

\begin{proof}[Sufficiency for $k\ge 2$]
By Nash-Williams' theorem~\cite{nw}, $G$ admits a feasible orientation. Let $D$ and $D'$ be any two feasible orientations of $G$. Form $\widehat G$ by joining a new vertex $r$ to a fixed vertex $u\in V$ by $2k+1$ parallel edges. Every cut separating $r$ from $u$ contains all these edges, and every other cut has the size of the corresponding cut of $G$. Hence $\lambda(\widehat G)\ge 2k+1$.

Extend $D$ and $D'$ by directing the same $k$ new edges toward $r$ and the remaining $k+1$ away from $r$. These feasible extensions agree at $r$. By property~\textup{(\ref{prop:connect})} of Proposition~\ref{pr:rooted}, a feasible flip sequence in $\widehat G$ joins them. Write $\widehat D_0,\ldots,\widehat D_m$ for its successive orientations and $D_i=\widehat D_i|_{E(G)}$ for $0\le i\le m$, so that $D_0=D$ and $D_m=D'$.

To see that each $D_i$ is feasible, take any $\emptyset\ne X\subsetneq V$. Put $\widehat X=X\cup\{r\}$ if $u\in X$ and $\widehat X=X$ otherwise. Then $\out_{D_i}(X)=\out_{\widehat D_i}(\widehat X)\ge k$. Deleting the flips of the new edges therefore gives a feasible sequence from $D$ to $D'$ in $G$.
\end{proof}

For necessity in Theorem~\ref{th:main}, if $\lambda(G)<2k$, a minimum cut has too few edges for $G$ to admit a feasible orientation. If $\lambda(G)=2k$, Nash-Williams' theorem gives a feasible orientation $D$. On a cut of size $2k$, exactly $k$ edges are directed each way in every feasible orientation, so none can be flipped. Thus $D$ and the orientation obtained by reversing all its edges belong to different components.

When $k=1$, Ito et al.~\cite[Theorem~1.3]{ito} showed that two strong orientations lie in the same component precisely when they agree on all cuts of size two. For general $k$, a single cut of size $2k$ gives the following lower bound on the number of components.

\begin{proposition}\label{pr:sharp}
Let $k\ge 1$ be an integer and let $G$ be an undirected graph with $\lambda(G)=2k$. Then $\Fk(G)$ has at least $\binom{2k}{k}$ connected components.
\end{proposition}
\begin{proof}
Fix a cut $\delta_G(W)$ of size $2k$. For each feasible orientation $D$, define
\[
 B(D)=\{e\in\delta_G(W): e\text{ is directed from }\bar W\text{ to }W\text{ in }D\}.
\]
Thus $B(D)$ is a set of edges of $G$, with $|B(D)|=\inn_D(W)=\out_D(W)=k$. A feasible flip preserves the direction of every edge of $\delta_G(W)$, so $B(D_1)=B(D_2)$ whenever $D_1$ and $D_2$ lie in the same component of $\Fk(G)$.

Fix a feasible orientation $D$, which exists by Nash-Williams' theorem~\cite{nw}. We show that for \emph{any} $e\in B(D)$ and $f\in\delta_G(W)\setminus B(D)$ there is a feasible orientation in which exactly $e$ and $f$ have changed direction on the cut. Write $e=u'\to u$ and $f=v\to v'$, where $u,v\in W$ and $u',v'\in\bar W$.

Let $X$ be the set of vertices reachable from $u$ in $D[W]$. No edge is directed from $X$ to $W\setminus X$. Thus every edge entering $W\setminus X$ enters from $\bar W$, and $e$ enters $W$ at $u\in X$. If $W\setminus X\ne\emptyset$, feasibility gives
\[
 k\le \inn_D(W\setminus X)\le \inn_D(W)-1=k-1.
\]
Hence $X=W$. Take a directed path $P$ from $u$ to $v$ in $D[W]$. Applying the same argument to $\bar W$ and its entering edge $f$, take a directed path $Q$ from $v'$ to $u'$ in $D[\bar W]$. Either path may have length zero. Traversing $e,P,f,Q$ in this order gives a directed cycle $C$ (Figure~\ref{fig:sharp-exchange}).

\begin{figure}[tbp]
\centering
\begin{tikzpicture}[x=1cm,y=1cm,font=\small]
 \filldraw[fill=black!6,draw=black!60,rounded corners=3pt] (0,-1.10) rectangle (3.79,1.35);
 \draw[black!65,rounded corners=3pt] (5.30,-1.10) rectangle (9.09,1.35);
 \node at (.42,1.03) {$W$}; \node at (8.62,1.03) {$\bar W$};
 \foreach \id/\xx/\yy in {b/3.05/.72,l/1.72/.72,ll/.97/.12,lb/1.74/-.49,c/3.05/-.49,
   f/6.04/-.49,h/7.25/-.49,j/8.03/.12,i/7.20/.72,a/6.04/.72}
   \node[point] (\id) at (\xx,\yy) {};
 \foreach \i/\j in {b/l,l/ll,ll/lb,lb/c,f/h,h/j,j/i,i/a}
   \draw[path arrow] (\i)--(\j);
 \node[above=1pt] at (b) {$u$}; \node[below=1pt] at (c) {$v$};
 \node[above=1pt] at (a) {$u'$}; \node[below=1pt] at (f) {$v'$};
 \node at (1.65,.12) {$P$}; \node at (7.35,.12) {$Q$};
 \draw[path arrow,very thick] (a)--node[above] {$e$} (b);
 \draw[path arrow,very thick] (c)--node[below] {$f$} (f);
\end{tikzpicture}
\captionsetup{font=footnotesize}
\caption{A directed cycle exchanging the cut edges $e$ and $f$. Only the edges of the cycle are shown.}
\label{fig:sharp-exchange}
\end{figure}
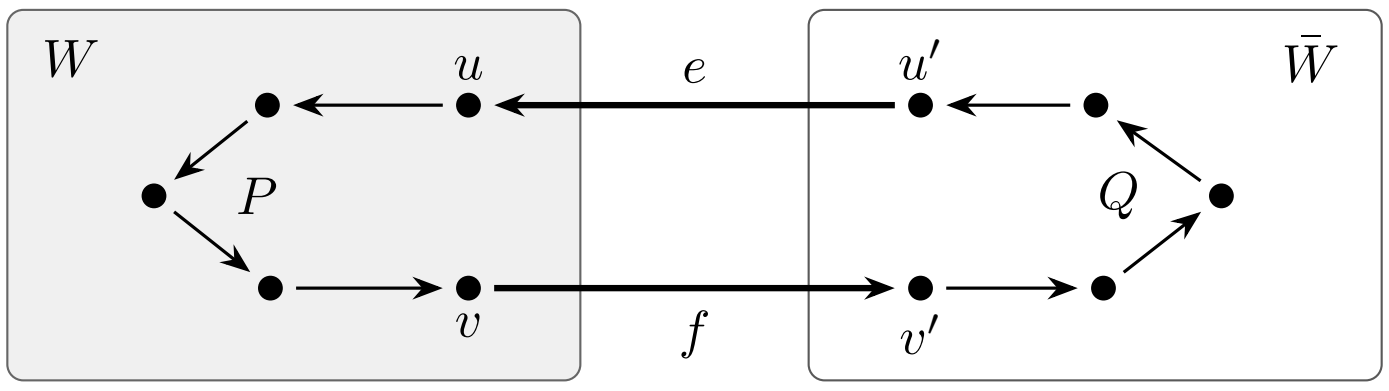

Reversing $C$ preserves every outdegree and hence every directed cut size by \eqref{eq:degree}. The resulting feasible orientation satisfies
\[
 B(D^C)=(B(D)\setminus\{e\})\cup\{f\}.
\]
Now fix any $B\subseteq\delta_G(W)$ with $|B|=k$. As long as $B(D)\ne B$, choose $e\in B(D)\setminus B$ and $f\in B\setminus B(D)$ and replace $D$ by $D^C$. Each exchange decreases $|B(D)\setminus B|$ by one, so eventually $B(D)=B$. The $\binom{2k}{k}$ choices for $B$ give orientations in distinct components.
\end{proof}

We have thus shown that $\Fk(G)$ is nonempty and connected if and only if $\lambda(G)\ge 2k+1$, completing the proof of Theorem~\ref{th:main}.

\section*{Acknowledgments}
This work was partially supported by JST ERATO Grant Number JPMJER2301,
by JSPS KAKENHI Grant Numbers
JP24K02901
and JP26K21777,
Japan, and by the Kayamori Foundation of Informational Science Advancement.

The author used GPT-6.2 Astra (OpenAI) to develop and check the proofs, construct examples, and draft and revise the manuscript. The author subsequently rewrote the manuscript, verified its contents, and takes full responsibility for the final version.

\end{document}